\documentclass{article}

\usepackage[utf8]{inputenc}
\usepackage[a4paper, top=2.2cm, bottom=2.5cm, left=2cm, right=2cm]
{geometry}
\usepackage{amsmath,amssymb,amsfonts,bm,amscd,mathtools}
\usepackage{graphicx}
\usepackage{caption, subcaption}
\usepackage{comment}
\usepackage{cite}
\usepackage{float}
\usepackage{appendix}
\usepackage{physics}
\usepackage{tcolorbox}
\usepackage{tikz}
\usetikzlibrary{cd}
\usepackage{array}
\usepackage{xcolor}
\usepackage{tikz-cd} 
\usepackage{amsthm}
\usepackage{amsmath}
\usepackage{authblk}

\usepackage{
	amsmath,
 	amsfonts,
  	amssymb,
 	amsthm,
        datetime,
	}

\usepackage{tikz-cd}
\usepackage{tikz}

\tikzset{Rightarrow/.style={double equal sign distance,>={Implies},->},
triple/.style={-,preaction={draw,Rightarrow}}}

\usepackage{rotating}

\usetikzlibrary{decorations.pathmorphing, decorations.pathreplacing,decorations.markings}
 \usetikzlibrary{backgrounds,}
 \usetikzlibrary{shapes}

\usepackage{color}

\usepackage{stmaryrd}
\usepackage[cal=boondoxo]{mathalfa}
\usepackage{mathtools}

\usepackage{hyperref}
\usepackage[capitalise]{cleveref}

\usepackage{a4wide}

\usepackage{mathabx}
\usepackage{mathbbol}
\usepackage{enumerate}
\usepackage{comment}
\usepackage{scalerel}

\newlength\bshft
\def\fakebold#1{\ThisStyle{\ooalign{$\SavedStyle#1$\cr%
  \kern-\bshft$\SavedStyle#1$\cr%
  \kern\bshft$\SavedStyle#1$}}}
\newcommand{\tj}[6]{\begin{bmatrix} #1 & #2 & #3\\ #4 & #5 & #6\end{bmatrix}}
\newcommand{\sj}[6]{\begin{Bmatrix} #1 & #2 & #3\\ #4 & #5 & #6\end{Bmatrix}} 
\newcommand{\qbinom}[2]{\genfrac{[}{]}{0pt}{}{#1}{#2}}
\newcommand{\tpsi}{\widetilde{\psi}}
\newcommand{\tpi}{\widetilde{\pi}}
\newcommand{\tD}{\widetilde{\Delta}}
\newcommand{\tc}{\widetilde{c}}
\newcommand{\pa}{\parallel}
\newcommand{\ap}{\nparallel}
\definecolor{capcol}{RGB}{225,140,40}
\newcommand{\Z}{{\mathbb Z}}
\newcommand{\R}{{\mathbb R}}
\newcommand{\C}{{\mathbb C}}
\newcommand{\Q}{{\mathbb Q}}

\newcommand{\N}{{\mathbb N}}

\newcommand{\qbin}{\genfrac{[}{]}{0pt}{}}

\def\be{\begin{equation}}
\def\ee{\end{equation}}
\def\bea{\begin{align}}
\def\eea{\end{align}}

\newcommand{\Pb}{{\boldsymbol{P}}}

\usetikzlibrary{arrows.meta, decorations.markings}

\tikzset{
  blackarrow/.tip={Stealth[color=black, length=9pt, width=6pt, line width=2pt]},
  endarrow/.style={-{blackarrow}},
  startarrow/.style={{blackarrow}-},
  midarrow/.style={postaction={decorate},
    decoration={markings, mark=at position #1 with {\arrow{blackarrow}}}},
  midarrow/.default=0.5,
}
\tikzset{
  blackarrowrev/.tip={Stealth[color=black, length=4.8pt, width=3.6pt, line width=0.4pt, reversed]},
  endarrowr/.style={-{blackarrowr}},
  startarrowr/.style={{blackarrowrev}-},
  midarrowr/.style={postaction={decorate},
    decoration={markings, mark=at position #1 with {\arrowreversed{blackarrow}}}},
  midarrowrev/.default=0.5,
}

\tikzset{
  mid<-/.style={
    postaction={
      decorate,
      decoration={
        markings,
        mark=at position 0.5 with {\arrow{<}}
      }
    }
  },
  mid->/.style={
    postaction={
      decorate,
      decoration={
        markings,
        mark=at position 0.5 with {\arrow{>}}
      }
    }
  }
}

\tikzset{
  upper<-/.style={
    postaction={
      decorate,
      decoration={
        markings,
        mark=at position 0.75 with {\arrow{<}}
      }
    }
  },
  upper->/.style={
    postaction={
      decorate,
      decoration={
        markings,
        mark=at position 0.75 with {\arrow{>}}
      }
    }
  }
}

\tikzset{
  lower<-/.style={
    postaction={
      decorate,
      decoration={
        markings,
        mark=at position 0.25 with {\arrow{<}}
      }
    }
  },
  lower->/.style={
    postaction={
      decorate,
      decoration={
        markings,
        mark=at position 0.25 with {\arrow{>}}
      }
    }
  }
}

\theoremstyle{plain}
\newtheorem{thm}{Theorem}[section]

\theoremstyle{definition}
\newtheorem{rem}[thm]{Remark}

\theoremstyle{definition}
\newtheorem{defn}[thm]{Definition}

\definecolor{myblue}{rgb}{0,.5,1}
\definecolor{mypurple}{rgb}{.75,0,.75}
\definecolor{mygreen}{rgb}{.3,.75,.1}

\definecolor{vcolor}{rgb}{0,.5,1}
\definecolor{pcolor}{rgb}{.75,0,.75}

\newcommand{\tikzdiagh}[2][]{\tikz[#1,anchor= center,very thick,baseline={([yshift=1ex+#2]current bounding box.center)}]}

\newcommand{\tikzdiag}[1][]{\tikzdiagh[#1]{-1.5ex}}
\tikzstyle{tikzdot}=[fill, circle, inner sep=2pt]
\tikzstyle{tikzstar}=[star,star points=6,star point ratio=3,fill, inner sep=1pt]

\tikzstyle{bund}=[black, double=white, double distance=3pt]
\tikzstyle{stdhl}=[red,double=red!30,double distance=1pt,line width=.8pt]
\tikzstyle{rstdhl}=[white,double=red!80,double distance=2pt]
\tikzstyle{bstdhl}=[white,double=black,double distance=2pt, line width=2pt]
\tikzstyle{vstdhl}=[vcolor,double=vcolor!30,double distance=1pt,line width=1.6pt]
\tikzstyle{pstdhl}=[mypurple,double=mypurple!30,double distance=1pt,line width=1.6pt]
\tikzstyle{nail}=[draw,color=black,fill=white!30,circle,inner sep=2pt]

\title{Fusion Rules for $\hat{Z}$-TQFT: Quantum 3j/6j Symbols for Knot Complements and Montesinos Knots}
\author{Pedro Guicardi, Weibing Guo, Minghao Ji}
\affil{California Institute of Technology, Pasadena, CA 91125, USA}
\date{\vspace{-1cm}}
\begin{document}
\maketitle

\begin{abstract}
We study quantum 3j and 6j symbols for Verma modules of generic weight and their duals. On the representation theory end, we study the diagrammatic calculus that can be attributed to tensor products of highest weight modules with lowest modules, making several surprising observations. On the quantum topology side, this translates to a comprehensive diagrammatic calculus for quantum invariants of link complements at generic $q$. We use the tools we develop to find a simple, closed-form formula for the Gukov-Manolescu series of general Montesinos knots. We also speculate on the TQFT structure of higher genus Heegaard splittings associated to these 3-manifold invariants. 
\end{abstract}

\tableofcontents

\section{Introduction}
The correspondence between 2d Conformal Field Theories (CFTs) and 3d Topological Quantum Field Theories (TQFTs) is one of the major discoveries in the formal study of QFT. The prime example of this fascinating relationship was first observed in the isomorphism between conformal blocks of Wess-Zumino-Witten theories and Hilbert spaces of Chern-Simons theories (\cite{Witten:1988hf}). This was later generalized to more general correspondences between Rational CFTs and TQFTs with finite-dimensional Hilbert spaces. However, there are few precise, computable examples of analogous CFT/TQFT correspondences for non-rational CFTs. Famously, one of these examples is the Liouville CFT, whose conformal blocks make up the Hilbert space of the Teichmüller (or Virasoro) TQFT (this was made precise in \cite{collier20243d}). \\ \\
This is in part because interesting non-rational 2d CFTs, with continuous spectra, say, that may also be solved exactly are very rare. A very interesting new candidate to study this correspondence is supplied by the $\hat{Z}$-TQFT (see \cite{GJ}), whose corresponding 2d CFT is currently unknown. In this work, we propose a version of the CFT/TQFT correspondence for this theory and initiate the study of a new chiral algebra. \\ \\
In the Seiberg-Moore formulation of RCFTs (\cite{moore1989classical}), one typically splits the modular data into \textit{braiding} and \textit{fusion}. In practice, we should know a lot about the braiding structure of the $\hat{Z}$-TQFT through studying the braiding of Verma modules of generic weight (see \cite{park2021inverted}, \cite{Park}). The fusion structure, however, is still largely unexplored. This motivates our study of quantum 3j and 6j symbols for Verma modules and their duals. \\ \\ 
In \cite{solovyev2024infinite}, quantum 3j and 6j symbols were studied for highest-weight Verma modules. However, for a more comprehensive diagrammatic framework, it was clear that the inclusion of duals and lowest-weight modules was necessary. In this paper, we provide the necessary extension to do this. 
\subsection*{Summary}
In Section \ref{sec: prelim}, we briefly introduce the necessary representation theory of $U_q(\mathfrak{sl}_2)$ to define $\hat{Z}$ invariants of link complements (for a large class of links). \\
In Section \ref{sec: q3j}, we give formulas for our quantum 3j symbols, 

\begin{align} \tag{\ref{eq:psi3j}}
\tj{x_1}{x_2}{x_{12}}{a_1}{a_2}{a}^{\tpsi} _J &=\delta_{a,a_1+a_2-J}\quad q^{\mu(\psi)} \tD^2(x_1,x_2,J)\notag\\ &\quad\times\sum_{k=0}^{a}(-1)^k\,x_1^{2k}\,q^{\,(-1-6a_1-2a_2+2J)k+3k^2} \qbinom{a}{k}_q\qbinom{J}{a_1-k}_q \frac{(x_1^{-2}q^{2a_1};q^{-2})_k\;(x_2^{-2}q^{2a_2};q^{-2})_{a-k}}{(x_{12}^{-2}q^{2a};q^{-2})_a}\notag
\end{align}

and present algebraic identities fulfilled by them, interpreting them diagrammatically. \\
In Section \ref{sec: q6j}, we give formulas for the quantum 6j symbols associated to our trivalent vertices, 

\begin{equation} \tag{\ref{eq: q6jsymbol}}
\begin{aligned}
&\sj{x_1}{x_2}{x_{12}}{x_3}{x_{123}}{x_{23}}
=(-1)^N\,x_2^{J_{12}+J_{23}-3N}\;\frac{(x_3^{-2}q^2;q^2)_{J_{12,3}}}
{(x_1^{-2}x_2^{-2}q^{2J_{12}+2};q^2)_{J_{12}}\;(x_{12}^{-2}x_3^{-2}q^{2J_{12,3}+2};q^2)_{J_{12,3}}}\\[6pt]
&\quad\times\frac{1}{(x_3^{-2}q^2;q^2)_{J_{23}}\;(x_{23}^{-2}q^2;q^2)_{J_{1,23}}}\;
\sum_{z}\;\qbinom{J_{12}}{z}_q\qbinom{J_{12,3}}{J_{23}-z}_q\;(x_1x_3)^{2z-2N}\\[6pt]
&\quad\times q^{\,3N^2+4N-J_{12}-J_{23}-2(N+1)z}\;(x_{123}^{2}q^2;q^2)_{N-z}\;(x_2^{-2}q^{2J_{23}+2};q^2)_{J_{12}-z}\\[6pt]
&\quad\times(x_1^{-2}q^{2J_{1,23}+2};q^2)_{z}\;(x_3^{-2}q^{2J_{12,3}+2};q^2)_{z}
\end{aligned}\;
\end{equation}

Again, we provide algebraic identities and relations fulfilled by the 6j-symbols and interpret them diagrammatically. \\
To demonstrate the computational power and simplicity of the tools developed in the previous sections, in Section \ref{sec: Montesinos}, we use our diagrammatic calculus to compute a closed-form expression for $\hat{Z}(S^3-K)$, where $K=M(e;\beta_1/\alpha_1,\dots,\beta_m/\alpha_m)$ is any Montesinos knot, 

\begin{equation}\tag{\ref{eq: montesinos}}
    F_{M(e;\,\beta_1/\alpha_1,\dots,\beta_m/\alpha_m)}(x,q)=\sum_{L}\,N(L)\,\prod_{i=1}^{m}T_{\beta_i/\alpha_i}(L).
\end{equation}

For non-fibered knots, this formula is, in general, not guaranteed to converge or stabilize. Interestingly, we find that for many non-fibered knots, it does converge. \\
In RCFTs, the 3j and 6j symbols determine the structure of higher genus Hilbert spaces of the corresponding TQFT. In Section \ref{sec: higher_genus}, we speculate on how our framework sheds light on the $\hat{Z}$-TQFT for Heegaard splittings. We test this proposal on an example calculation at genus 2. 

\section{Preliminaries}\label{sec: prelim}
\subsection{\texorpdfstring{$U_q(\mathfrak{sl}_2)$}{Uq(sl2)} Conventions}
Let $U_q(\mathfrak{sl}_2)$ be the $\mathbb{Q}((q))$-algebra generated by $E,F,K,\text{ and }K^{-1} $ subject to the relations, 
$$
\begin{matrix}
    KE =q^2 EK &&&&&& KF = q^{-2}FK\\ \\ \\
    KK^{-1} = K^{-1}K =1 &&&&&& EF-FE = \frac{K-K^{-1}}{q-q^{-1}}
\end{matrix}$$

With comultiplication $\Delta: U_q(\mathfrak{sl_2}) \rightarrow U_q(\mathfrak{sl_2}) \otimes U_q(\mathfrak{sl_2})$ given by, 
$$\Delta(K^{\pm1}) = K^{\pm1}\otimes K^{\pm1}$$
$$\Delta(F) = F\otimes 1 +K^{-1}\otimes F$$
$$\Delta(E) = E\otimes K +1\otimes E$$

And counit, $\varepsilon(K^{\pm1}) = 1$, $\varepsilon(E) = \varepsilon(F) =0$. Additionally, we have the antipode, 
\begin{align*}
S(E)=-EK^{-1}\\
S(F) = -KF\\
S(K^{\pm1}) = K^{\mp1 }
\end{align*}

Let $[\cdot]$ be the $q$ numbers and $\qbin{\cdot}{\cdot}$ the $q$ binomials defined by,
$$[n] = \frac{q^n-q^{-n}}{q-q^{-1}} \hspace{10mm } [n]! = [n][n-1]...[1] \hspace{10mm }\qbin{m}{n} = \frac{[m]!}{[n]![m-n]!}$$
Additionally, let us define $q$-Pochammer analogue for the quantum binomials, 
$$\qbin{n}{k}_q \equiv \frac{(q^2,q^2)_n}{(q^2,q^2)_k (q^2,q^2)_{n-k}}$$
They are related by,
$$\qbin{n}{k} = q^{-k(n-k)}\qbin{n}{k}_q$$
The universal R-matrix, $\mathcal{R}\in U_q(\mathfrak{sl}_2)^{\otimes2}$, is given by, 

$$\mathcal{R} = q^{\frac{1}{2}H\otimes H} \sum_{n\geq 0} \frac{(q-q^{-1})^n}{[n]!}q^{\frac{n(n-1)}{2}}E^n \otimes F^n$$

\subsubsection{Verma Module Representations}
For a generic complex weight $\lambda \in \C$, the highest weight Verma module $M_\lambda = M(\lambda)$ is an infinite dimensional representation over $\Q((x,q))$, where $x=q^{2\lambda+1}$. It has basis $(v_{\lambda, 0}, v_{\lambda,1},...)$ with $U_q(\mathfrak{sl}_2)$ action given by, 
\begin{gather*}
    K\cdot v_{\lambda,i} = xq^{-2i-1}v_{\lambda,i}\\
    F\cdot v_{\lambda,i} = [2\lambda-i] v_{\lambda,i+1}\\
    E\cdot v_{\lambda,i} = [i] v_{\lambda,i-1}
\end{gather*}
Where we use the shorthand, 
$$[2m \lambda +n] := \frac{x^m q^{n-m} - x^{-m} q^{m-n}}{q-q^{-1}}$$

On the tensor product $M(\lambda_1)\otimes M(\lambda_2)$, the R-matrix is explicitly given in these conventions by, 
$$R:M_{\lambda_1}\otimes M_{\lambda_2}\rightarrow M_{\lambda_2}\otimes M_{\lambda_1}$$
$$R(v_{\lambda_1,a_1} \otimes v_{\lambda_2, a_2}) = \sum_{k\geq 0} (R^{x_1,x_2})^{a_2+k,a_1-k }_{a_1,a_2} v_{\lambda_2,a_2+k}\otimes v_{\lambda_1,a_1-k}$$
With, 
\begin{align}
 \label{eq: rmatrix}(R_{x_1,x_2})^{a_2',a_1' }_{a_1,a_2} = \delta_{a_1'-a_1,a_2-a_2'} \delta_{n,a_2'-a_2} q^{\frac{1}{2}} x_1^{-\frac{1}{2}} x_2^{-\frac{1}{2}}q^{a_1+a_2 +2a_1a_2-n +2a_1n -3a_2 n -2n^2 } x_1^{-a_2-n} x_2^{-a_1+2n}  \\ \times \qbin{a_1}{n} \prod^n_{j=1}(1-x_2^{-2}q^{2(a_2+j)}) \notag
 \end{align} 
 In the same spirit, the R-matrix has an inverse, corresponding to negative crossings, which may be shown to obey,
 \begin{align}
(R^{-1}_{x_1,x_2})^{a_2',a_1'}_{a_1,a_2} = \frac{\tilde{c}_{x_1,a_1} \tilde{c}_{x_2,a_2}}{\tilde{c}_{x_1,a_1'}\tilde{c}_{x_2,a_2'}}(R_{x_2^{-1},x_1^{-1}})^{a_1',a_2'}_{a_2,a_1}|_{q\to q^{-1}}
 \end{align}
 Where $\tilde{c}_{x,a} = x^{-a-\frac{1}{2}}q^{a(a+1)}$. 
 
 \subsubsection{Lowest Weight Verma Modules}
 For a generic complex weight $\lambda \in \C$, the lowest weight Verma module $ M^-(\lambda)$ is an infinite dimensional representation over $\Q((x,q))$, where $x=q^{2\lambda+1}$. It has a basis $(v^-_{\lambda, -1}, v^-_{\lambda,-2},...)$ with $U_q(\mathfrak{sl}_2)$ action given by, 
\begin{gather*}
    K\cdot v^-_{\lambda,-i} = xq^{2i-3}v^-_{\lambda,-i}\\
    E\cdot v^-_{\lambda,-i} = [2\lambda+i-1] v^-_{\lambda,-i-1}\\
    F\cdot v^-_{\lambda,-i} = [-i+1] v^-_{\lambda,-i+1}
\end{gather*}
\subsubsection{Dual Verma Modules}
In the theory of Hopf algebras, the dual representation to $M(\lambda)$, $M(\lambda)^*$, is defined through the antipode. If $v^* \in M(\lambda)^*$ and $v \in M(\lambda)$, then $v^*:M(\lambda) \rightarrow \Q((x,q))$ is a linear map with $U_q(\mathfrak{sl_2})$ action determined through, 
$$(u\cdot v^*)(v)  = v^*(S(u)\cdot v) \hspace{20mm} \forall u\in U_q(\mathfrak{sl_2})$$
Using this, one easily checks that,
\begin{align}M^*_\lambda \cong M^-(-\lambda) \label{eq: dual_identification}\end{align}

\subsubsection{Principle Series Module Extension} \label{sec: extension}
 The key observation from \cite{park2021inverted} is that the R-matrix for Verma modules may be analytically continued to all states $a_i \in \Z$, not just $a_i\geq0$. This is done by extending the $ q$-Pochhammer symbols in a simple way, 

$$(a,q)_n = \frac{(a,q)_\infty}{(aq^n,q)_\infty}$$

So that, 
\begin{align} (a,q)_{-n} = \frac{1}{(aq^{-n},q)_n} =\frac{1}{(aq^{-1},q^{-1})_n}  \label{eq:qpoch_extension} \end{align}

For instance, this allows us to extend the domain of the q-Binomial coefficients, 
$$\qbin{n}{k}_q := \lim_{\epsilon\to0}\frac{((1+\epsilon)q^2;q^2)_n}{((1+\epsilon)q^2;q^2)_k\,((1+\epsilon)q^2;q^2)_{n-k}}$$
More importantly, it means we can extend the domain of the R-matrix \eqref{eq: rmatrix}. The admissible sign diagrams are given by \cite{park2021inverted}, 

\begin{equation}
    \label{eq: inverted_Rmatrix}
    \begin{tikzcd}
    \tikzdiag[scale=1.5]{
\draw[bstdhl,endarrow] (1,0) node[black,below=1mm,right=1mm]{\small $+$}--(0,1)node[black,above=1mm, left=1mm]{\small $+$};
\draw[bstdhl, endarrow] (0,0) node[black,below=1mm, left=1mm]{\small $+$}--(1,1)node[black,above=1mm, right=1mm]{\small $+$};
} & 
\tikzdiag[scale=1.5]{
\draw[bstdhl,endarrow] (1,0) node[black,below=1mm,right=1mm]{\small $+$}--(0,1) node[black,above=1mm, left=1mm]{\small $-$};
\draw[bstdhl, endarrow] (0,0) node[black,below=1mm, left=1mm]{\small $-$}--(1,1)node[black,above=1mm, right=1mm]{\small $+$};
} & 
\tikzdiag[scale=1.5]{
\draw[bstdhl, endarrow] (0,0) node[black,below=1mm, left=1mm]{\small $-$}--(1,1)node[black,above=1mm, right=1mm]{\small $-$};
\draw[bstdhl,endarrow] (1,0) node[black,below=1mm,right=1mm]{\small $-$}--(0,1)node[black,above=1mm, left=1mm]{\small $-$};
}
&
\tikzdiag[scale=1.5]{
\draw[bstdhl, endarrow] (0,0) node[black,below=1mm, left=1mm]{\small $+$}--(1,1)node[black,above=1mm, right=1mm]{\small $-$};
\draw[bstdhl,endarrow] (1,0) node[black,below=1mm,right=1mm]{\small $-$}--(0,1)node[black,above=1mm, left=1mm]{\small $+$};
}\\
(R_{x_1,x_2})^{a_2',a_1' }_{a_1,a_2} & (R_{x_1,x_2})^{a_2',a_1' }_{a_1,a_2} & (R^{-1}_{x_1,x_2})^{a_2',a_1' }_{a_1,a_2} & (R^{-1}_{x_1,x_2})^{a_2',a_1' }_{a_1,a_2} \\
a_1,a_2,a_1',a_2'\geq 0 & a_1,a_2'<0 \quad a_2,a_1' \geq 0 & a_1,a_2,a_1',a_2'< 0 & a_1,a_2'\geq 0 \quad a_2,a_1' < 0
\end{tikzcd}
\end{equation}

The extension to negative states $n<0$ may be viewed as allowing the strands to have states in a principal series module, $\Pb_\lambda$. Let $1_{\lambda +2n}$ denote the relevant weight spaces, for $n\in \Z$, then we are considering states in,

\[
\begin{tikzcd}[execute at end picture={
    \draw[decorate, decoration={brace, mirror, amplitude=5pt}]
      ([yshift=-2pt]M.west |- \tikzcdmatrixname.south) --
      ([yshift=-2pt]R.east |- \tikzcdmatrixname.south)
      node[midway, below=6pt] {$M(\lambda)$};
      \draw[decorate, decoration={brace, amplitude=4pt}]
      ([yshift=2pt]Z.west |- \tikzcdmatrixname.north) --
      ([yshift=2pt]L.east |- \tikzcdmatrixname.north)
      node[midway, above=5pt] {$M^-(\lambda +2)$};
  }]
\Pb_{\lambda} =& |[alias=Z]| \cdots \arrow{r} & 1_{\lambda+4} \arrow[r,"F"] & |[alias=L]| 1_{\lambda+2} \arrow[r,"F"] & |[alias=M]| 1_{\lambda} \arrow[r, "F"] & 1_{\lambda-2} \arrow[r, "F"] &  1_{\lambda-4} \arrow[r] & |[alias=R]| \cdots 
\end{tikzcd}
\]

Notice that the transformation $x\rightarrow x^{-1}$ corresponds to $\lambda\rightarrow -\lambda-2$. In light of \eqref{eq: dual_identification}, this allows us to identify upward moving strands and downward moving strands as duals of each other, 
\[
\tikzdiag[scale=1]{
\draw[bstdhl, endarrow] (0,0) node[below,black]{$M(\lambda)$}--(0,2) node[black, pos=0.5,right ]{$(x,a)$};
}\quad  = \quad \tikzdiag[scale=1]{
\draw[bstdhl, startarrow] (0,0) node[below,black]{$M^*(\lambda)$} --(0,2) node[black, pos=0.5,right]{$(x^{-1},-1-a)$};
}
\]
For this reason, we will sometimes write $a^* = -1-a$. 

\subsection{Invariants from Verma Modules}

Let $D$ be the diagram of a knot or a link. An \textbf{inversion datum}, $I$, for $D$ is assignment of signs $\{+,-\}$ to each arc in the diagram $D$ such that all crossings are labeled by the admissible signs in \eqref{eq: inverted_Rmatrix}. If $D$ admits an inversion datum, to $(D,I)$ we may assign a state sum using the graphical rules below. 
\begin{equation} \label{eq: fragment_assignment}
\begin{tikzcd}
&\tikzdiag[scale=1.5]{
\draw[bstdhl,endarrow] (1,0) node[black,below=1mm,right=1mm]{\small $(x_2,a_2)$}--(0,1)node[black,above=1mm, left=1mm]{\small $(x_2,a_2')$};
\draw[bstdhl, endarrow] (0,0) node[black,below=1mm, left=1mm]{\small $(x_1,a_1)$}--(1,1)node[black,above=1mm, right=1mm]{\small $(x_1,a_1')$};
}
\arrow{r} 
& \hspace{4mm }(R_{x_1,x_2})^{a_2',a_1'}_{a_1,a_2} \\
&\tikzdiag[scale=1.5]{
\draw[bstdhl, endarrow] (0,0) node[black,below=1mm, left=1mm]{\small $(x_1,a_1)$}--(1,1)node[black,above=1mm, right=1mm]{\small $(x_1,a_1')$};
\draw[bstdhl,endarrow] (1,0) node[black,below=1mm,right=1mm]{\small $(x_2,a_2)$}--(0,1)node[black,above=1mm, left=1mm]{\small $(x_2,a_2')$};
}
\arrow{r} 
& \hspace{4mm }(R^{-1}_{x_1,x_2})^{a_2',a_1'}_{a_1,a_2} \\
\tikzdiag[scale=1.5]{
\draw[bstdhl, endarrow] (0,0) arc (0:180:0.5) node[black,midway,above=1mm]{\small $(x,a)$};
}
\arrow{r} 
& \hspace{4mm }\Tilde{c}_{x,a}\cdot q^{a+\frac{1}{2}}x^{-\frac{1}{2}} & 
\tikzdiag[scale=1.5]{
\draw[bstdhl, startarrow] (0,0) arc (0:180:0.5) node[black,midway,above=1mm]{\small $(x,a)$};
}
\arrow{r} 
& \hspace{4mm }\Tilde{c}_{x,a}\cdot q^{-a-\frac{1}{2}}x^{\frac{1}{2}} \\
\tikzdiag[scale=1.5]{
\draw[bstdhl, endarrow] (0,0) arc (0:-180:0.5) node[black,midway,below=1mm]{\small $(x,a)$};
}
\arrow{r} 
& \hspace{4mm }\Tilde{c}^{-1}_{x,a}\cdot q^{-a-\frac{1}{2}}x^{\frac{1}{2}} & 
\tikzdiag[scale=1.5]{
\draw[bstdhl, startarrow] (0,0) arc (0:-180:0.5) node[black,midway,below=1mm]{\small $(x,a)$};
}
\arrow{r} 
& \hspace{4mm }\Tilde{c}^{-1}_{x,a}\cdot q^{a+\frac{1}{2}}x^{-\frac{1}{2}} 
\end{tikzcd}
\end{equation}

\begin{defn}\label{def: FK_definition}
    Let $D$ be a link diagram treated as a $(1,1)$-tangle. If $D$ admits an inversion datum $I$, we let $Z(D,I)$ be the quantity acquired by following the set of rules below,
    \begin{enumerate}
        \item to each component, $K_i$, of $D$, associate a formal holonomy, or color, $x_i$
        \item divide the diagram into the elementary fragments of \eqref{eq: fragment_assignment}
        \item to each edge connecting two elementary fragments, we associate a state $v_{\lambda_i,a}\in \Pb_{\lambda_i}$, where $x_i = q^{2\lambda_i+1}$ is the color of the component and the sign of $a$ corresponds to the labeling of the arc in $I$ ($a\geq0$ if labeled $+$ and $a<0$ if labeled $-$)
        \item to each elementary fragment, we associate weights according to the rules in \eqref{eq: fragment_assignment}
        \item multiply the weights together over all the fragments and take the sum over all possible states 
    \end{enumerate}
\end{defn}

We say a link $L$ is \textbf{nice} (see \cite{park20223}) if it admits a diagram $D$ and inversion datum $I$ such that $Z(D,I)$ is absolutely convergent in $\mathbb{Z}[q,q^{-1}][[x^{-1}]]$. Then we have, 
\begin{thm}\cite{park20223}
    For any nice link $L$, the two-variable series, 
    $$F_L(x,q) = \epsilon_{D,I} (x-x^{-1})Z(D,I)$$ is a topological invariant of links satisfying the Gukov-Manolescu conjecture \cite{GM}. Above $\epsilon_{D,I} \in \{-1,1\}$ is a sign determined by $(D,I)$. 
\end{thm}
\begin{rem}
    Our conventions differ from those of \cite{park2021inverted} by, $F^{\text{ours}}_L(x,q) = F^{\text{Park}}_L(x^2,q^2) $. We also use a different basis for our modules, so the expressions for the $R$-matrices and $3j$-symbols (see \cite{Park2}) differ. 
\end{rem}

\section{Quantum 3j Symbols} \label{sec: q3j}
The tensor products of highest weight Verma modules $M_{\lambda_1}\otimes M_{\lambda_2}$ decomposes as a direct sum, 
$$M_{\lambda_1}\otimes M_{\lambda_2} \cong \bigoplus_{J\geq 0} M_{\lambda_1 +\lambda_2 -J}$$
In \cite{solovyev2024infinite}, the coefficients of the $U_q(\mathfrak{sl}_2)$ embedding $\psi_J: M_{\lambda_1+\lambda_2-J} \rightarrow M_{\lambda_1}\otimes M_{\lambda_2}$ and the $U_q(\mathfrak{sl}_2)$ projection $\pi_J: M_{\lambda_1}\otimes M_{\lambda_2} \rightarrow M_{\lambda_1+\lambda_2-J}$ were explicitly calculated. There, it was unclear how to proceed with the extension described in \ref{sec: extension}. As a result, the 3j-symbols and 6j-symbols were not well-defined as diagrammatic objects. For instance, the identities rotating 3j-symbols using cups and caps into one another (see (4.9) in \cite{KirillovReshetikhin1989}) were not fulfilled.  In this work, we fix this by making a choice of $U_q(\mathfrak{sl}_2)$-morphisms $\psi$ and $\pi$ that are compatible with the extension \ref{sec: extension}. The result is a full diagrammatic calculus for 3j and 6j symbols of Verma modules. \\
Assuming $a\in \N$, in our conventions, the quantum 3j-symbols (or Quantum Clebsch-Gordan coefficients) are given by, 

\begin{align} \label{eq:psi3j}
\tj{x_1}{x_2}{x_{12}}{a_1}{a_2}{a}^{\tpsi} _J &=\delta_{a,a_1+a_2-J}\quad q^{\mu(\psi)} \tD^2(x_1,x_2,J)\notag\\ &\quad\times\sum_{k=0}^{a}(-1)^k\,x_1^{2k}\,q^{\,(-1-6a_1-2a_2+2J)k+3k^2} \qbinom{a}{k}_q\qbinom{J}{a_1-k}_q \frac{(x_1^{-2}q^{2a_1};q^{-2})_k\;(x_2^{-2}q^{2a_2};q^{-2})_{a-k}}{(x_{12}^{-2}q^{2a};q^{-2})_a}
\end{align}
and
\begin{align}\label{eq:pi3j}
\tj{x_1}{x_2}{x_{12}}{a_1}{a_2}{a}^{\tpi} _J &=\delta_{a,a_1+a_2-J} \quad q^{\mu(\pi)} \frac{(q-q^{-1})^J}{\tD^2(x_1,x_2,J)}\notag\\
&\quad\times\frac{(q^2;q^2)_{a_1}(q^2;q^2)_{a_2}}{(q^2;q^2)_a(q^2;q^2)_J}\; \frac{(x_{12}^{-2}q^{2};q^2)_a}{(x_1^{-2}q^2;q^2)_{a_1}\,(x_2^{-2}q^2;q^2)_{a_2}}\;\cdot\; \tj{x_1}{x_2}{x_{12}}{a_1}{a_2}{a}^{\tpsi}
\end{align}
where the normalization factor and overall monomial factors are given by,
\begin{align}
\tD^2(x_1,x_2,J):=\frac{q^{J(J-1)/2}}{(q-q^{-1})^J}\;\frac{(x_1^{-2}q^2;q^2)_J\,(x_2^{-2}q^2;q^2)_J}{(x_{12}^{-2}q^{-2J};q^2)_J}\, \\
q^{\mu(\psi)}:=(-1)^{J/2+a_1}\;x_2^{\,a_2-a}\;x_1^{-2a}\;q^{\,2a_1+3a_1^2+2a_2+3a_1a_2-3J-a_1J+a_2J-2J^2}\;\\
q^{\mu(\pi)}:= (-1)^J\;q^{\,-2a_2(1+J)-2a_1(1+a_2+J)+J(4+3J)+J(J+1)/2}\;x_1^{2(a_2-J)}\;x_2^{2(a_1-J)}\;
\end{align}

\begin{rem}In general, for a tensor product $M_{\lambda_i}\otimes M_{\lambda_j}$, we adopt the following notation, which will be useful for later sections. The allowed weights in the decomposition $M_{\lambda_i}\otimes M_{\lambda_j} \cong \bigoplus_{J_{ij}\in \N} M_{\lambda_i +\lambda_j -J_{ij}}$ will be denoted $\lambda_{ij} = \lambda_i +\lambda_j -J_{ij}$. The states in the 3j symbols are thus labeled $a_{ij}= a_i+a_j -J_{ij}$ and the holonomies are related $x_{ij} = x_ix_j q^{-2J_{ij}-1}$. The tuple $(x_{12},a_{12})$ is determined from $(x_1,a_1)$ and $(x_2,a_2)$ by simply specifying the integer $J_{12}$. Due to this, we often just write $J_{12}$ instead of the full tuple $(x_{12},a_{12})$. Furthermore, when $\lambda_1$ and $\lambda_2$ are clear, we write $J= J_{12}$. \end{rem}
We interpret them diagrammatically through trivalent vertices, or fusion of Verma colored Wilson lines, 
\[
\begin{tikzcd}
    \tikzdiag[yscale=-2]{
\draw[bstdhl,midarrow=0.5] (0,1)node[black, below]{\small $(x_{1},a_1)$} --(1,0.5)  ;
\draw[midarrow=0.5,bstdhl](2,1) node[black,below]{$(x_{2},a_2)$}  --(1,0.5);
\draw[midarrow=0.5, bstdhl](1,0.5) node[black,tikzdot]{} --(1,0) node[black,above]{$(x_{12},a_{12})$};
} 
\arrow{r} & \hspace{4mm}
\tj{x_1}{x_2}{x_{12}}{a_1}{a_2}{a_{12}}^{\tpi} \\
\tikzdiag[yscale=2]{
\draw[bstdhl,midarrowr=0.5] (0,1)node[black, above]{\small $(x_{1},a_1)$} --(1,0.5)  ;
\draw[midarrowr=0.5,bstdhl](2,1) node[black,above]{$(x_{2},a_2)$}  --(1,0.5) ;
\draw[midarrowr=0.5, bstdhl](1,0.5) node[black,tikzdot]{} --(1,0) node[black,below]{$(x_{12},a_{12})$};
} 
\arrow{r} & \hspace{4mm}
\tj{x_1}{x_2}{x_{12}}{a_1}{a_2}{a_{12}}^{\tpsi}
\end{tikzcd}
\]

By viewing Eqs. \eqref{eq:pi3j} and \eqref{eq:psi3j} in light of the extension \eqref{eq:qpoch_extension}, we can treat them as generalizations of the 3j-symbols in \cite{solovyev2024infinite} as our symbols allow:
\begin{itemize}
\item Strands with only highest weight modules: $J\ge0$ and $a_1,a_2,a\ge0$ (considered in \cite{solovyev2024infinite}). This is the case already discussed here. $$ \bigoplus_{J\geq0}M_{\lambda_1+\lambda_2-J} \cong M_{\lambda_1}\otimes M_{\lambda_2}$$
\item Two highest weight strands and one lowest weight strands: $J\le-1$, one of $a_1,a_2$ is $\le-1$ and $a\ge0$. This corresponds to mappings to/from the $U_q(\mathfrak{sl}_2)$ submodules, 
\begin{align} \label{eq: mixed_tensors2} \bigoplus_{J\leq -1} M_{\lambda_1+\lambda_2-J} \subset M_{\lambda_1}\otimes M^-_{\lambda_2} \\ 
\bigoplus_{J\leq -1} M_{\lambda_1+\lambda_2-J} \subset M^-_{\lambda_1}\otimes M_{\lambda_2}  \notag\end{align}
\end{itemize}

In \eqref{eq:pi3j} and \eqref{eq:psi3j}, the formulas for the quantum 3j-symbols assume the fused state is positive $a\geq 0$. In principle, to get $a<0$, one can simply dualize the setting of \cite{solovyev2024infinite} and compute the quantum 3j-symbols for the isomorphism $\bigoplus_{J\leq-1}M^-_{\lambda_1+\lambda_2-J} \cong M^-_{\lambda_1}\otimes M^-_{\lambda_2}$. Then, the same extension trick we are using gives the regimes, 

\begin{itemize}
    \item Strands with only lowest weight modules: $J\le-1$ and $a_1,a_2,a\le-1$. This corresponds to,
    $$\bigoplus_{J\leq-1}M^-_{\lambda_1+\lambda_2-J} \cong M^-_{\lambda_1}\otimes M^-_{\lambda_2}$$
    \item Two lowest weight strands and one highest weight strands: $J\geq0$, one of $a_1,a_2$ is $\le-1$ and $a\le -1$. This corresponds to mappings to/from the $U_q(\mathfrak{sl}_2)$ submodules, 
    \begin{align}\bigoplus_{J\geq0} M^-_{\lambda_1+\lambda_2-J} \subset M_{\lambda_1}\otimes M^-_{\lambda_2} \label{eq: mixed_tensors1} \\ 
\bigoplus_{J\geq 0} M^-_{\lambda_1+\lambda_2-J} \subset M^-_{\lambda_1}\otimes M_{\lambda_2} \notag \end{align}

\end{itemize}
In this paper, we define these mappings through the rotation identities in the next section. 

\subsection{Properties}
A Verma module can be connected with its dual using a cap/cup connection. This should allow us to rotate them as honest diagrams. Indeed, we find,
With $x_{12}=x_1x_2q^{-2J-1}$, $a=a_1+a_2-J$, and $\tc_{x,a}=q^{a(a+1)}\,x^{-a-\frac12}$, the rotations takes the form,
\subsubsection*{Rotational Symmetry}
\begin{align} \label{eq: psi_rot}
\tj{x_1}{x_2}{x_{12}}{a_1}{a_2}{a}^{\tpsi}_J\;\cdot\;\tc_{x_2,a_2}\,q^{-a_2-\frac12}x_2^{\frac12}
&=F_1(x_1,x_2,J)\;\tj{x_{12}}{x_2^{-1}}{x_1}{a}{-1-a_2}{a_1}^{\tpi}_{-J-1}\\[6pt]
\tj{x_1}{x_2}{x_{12}}{a_1}{a_2}{a}^{\tpi}_J\;\cdot\;\tc_{x_1,a_1}^{\,-1}\,q^{a_1+\frac12} x_1^{-\frac12}&=F_2(x_1,x_2,J)\;\tj{x_1^{-1}}{x_{12}}{x_2}{-1-a_1}{a}{a_2}^{\tpsi}_{-J-1} \label{eq:pi_rot}
\end{align}

where, 
\begin{equation*}
F_1(x_1,x_2,J)\;=\;
\frac{i\,(-1)^{J+1}\,(q-q^{-1})\;q^{\,J^2+\frac12}\;x_2^{\,1-J}}{1-x_2^2}\;
\frac{\Bigl(\dfrac{q^2}{x_1^2};q^2\Bigr)_{J}}{\Bigl(\dfrac{q^{2J+2}}{x_1^2x_2^2};q^2\Bigr)_{J}}\,,
\end{equation*}

\begin{equation*}
F_2(x_1,x_2,J)\;=\;
\frac{i\,(-1)^{J+1}\,(1-x_1^2)\;x_1^{\,J}}{(q-q^{-1})\;q^{\,(J+1)^2+\frac12}}\;
\frac{\Bigl(\dfrac{q^{2J+2}}{x_1^2x_2^2};q^2\Bigr)_{J+1}}{\Bigl(\dfrac{1}{x_2^2};q^2\Bigr)_{J+1}}\,.
\end{equation*}

The factor $i$ comes from the $(-1)^{J/2}$, and it cancels out in actual equations because $F_1$ and $F_2$ always appear in pairs. Interestingly, the product of the two coefficients is,
\begin{equation*}
F_1(x,x^{-1},J)\,F_2(x^{-1},x,J)=\frac{q^{2J+1}-q^{-2J-1}}{x-x^{-1}}\,
\end{equation*}
The rotations may be depicted graphically as, 

\begin{equation}\tag{\ref{eq: psi_rot}}
    \tikzdiag[yscale=2]{
    \draw[bstdhl,midarrowr=0.5] (0,1)node[black, above]{\small $(x_{1},a_1)$} --(1,0.5)  ;
\draw[midarrowr=0.5,bstdhl](2,1) node[black,left]{$(x_{2},a_2)$}  --(1,0.5) ;
\draw[bstdhl] (2,1) ..controls (2.5,1.25) and (3,1.25) .. (3,0);
\draw[midarrowr=0.5, bstdhl](1,0.5) node[black,tikzdot]{} --(1,0) node[black,below]{$(x_{12},a_{12})$};
    } \quad = \quad F_1(x_1,x_2,J) \cdot \tikzdiag[yscale=-2]{
\draw[bstdhl,midarrow=0.5] (0,1)node[black, below]{\small $(x_{12},a_{12})$} --(1,0.5)  ;
\draw[midarrowr=0.5,bstdhl](2,1) node[black,below]{$(x_{2},a_2)$}  --(1,0.5);
\draw[midarrow=0.5, bstdhl](1,0.5) node[black,tikzdot]{} --(1,0) node[black,above]{$(x_{1},a_{1})$};
} 
\end{equation}

\begin{equation}
    \tag{\ref{eq:pi_rot}}
    \tikzdiag[yscale=-2]{
    \draw[bstdhl] (0,1) ..controls (-0.5,1.25) and (-1,1.25) .. (-1,0);
\draw[bstdhl,midarrow=0.5] (0,1)node[black,below=2mm,right=0.5mm]{\small $(x_{1},a_1)$} --(1,0.5)  ;
\draw[midarrow=0.5,bstdhl](2,1) node[black,below]{\small $(x_{2},a_2)$}  --(1,0.5);
\draw[midarrow=0.5, bstdhl](1,0.5) node[black,tikzdot]{} --(1,0) node[black,above]{\small $(x_{12},a_{12})$};
} \quad = \quad F_2(x_1,x_2,J) \cdot \tikzdiag[yscale=2]{
\draw[bstdhl,midarrow=0.5] (0,1)node[black, above]{\small $(x_{1},a_1)$} --(1,0.5)  ;
\draw[midarrowr=0.5,bstdhl](2,1) node[black,above]{$(x_{12},a_{12})$}  --(1,0.5) ;
\draw[midarrowr=0.5, bstdhl](1,0.5) node[black,tikzdot]{} --(1,0) node[black,below]{$(x_{2},a_{2})$};
} 
\end{equation}

The rotated $\psi$ and $\pi$ symbols are the couplings in the regime of \eqref{eq: mixed_tensors2}. To extend to the regime $a<0$ as described in \eqref{eq: mixed_tensors1}, we define the $a<0$ symbols through the identities above, imposing them to be true. Thus, one can go between the regimes \eqref{eq: mixed_tensors1} and \eqref{eq: mixed_tensors2} by rotating with caps and cups. Explicitly, let $J\ge0$ and $a_1,a_2,a\ge0$. Applying \eqref{eq:pi_rot} to the symbol on the right-hand side of \eqref{eq: psi_rot}, and \eqref{eq: psi_rot} to the symbol on the right-hand side of \eqref{eq:pi_rot}, we define

\begin{align}
&\tj{x_{12}^{-1}}{x_1}{x_2^{-1}}{-1-a}{a_1}{-1-a_2}^{\tpsi}_{J}
:=\frac{\tc_{x_{12},a}^{\,-1}\,q^{a+\frac12}x_{12}^{-\frac12}}{F_2(x_{12},x_2^{-1},-J-1)}\;\tj{x_{12}}{x_2^{-1}}{x_1}{a}{-1-a_2}{a_1}^{\tpi}_{-J-1}\notag\\[6pt]
&\qquad=\frac{\tc_{x_{12},a}^{\,-1}\,q^{a+\frac12}x_{12}^{-\frac12}\;\cdot\;\tc_{x_2,a_2}\,q^{-a_2-\frac12}x_2^{\frac12}}{F_1(x_1,x_2,J)\;F_2(x_{12},x_2^{-1},-J-1)}\;\tj{x_1}{x_2}{x_{12}}{a_1}{a_2}{a}^{\tpsi}_{J}\notag\\[6pt]
&\qquad=q^{\,a_2^2-a^2}\,x_{12}^{\,a-J}\,x_2^{-a_2-J}\;\frac{x_2-x_2^{-1}}{x_{12}-x_{12}^{-1}}\;\frac{(x_{12}^{2}q^2;q^2)_J}{(x_2^{-2}q^2;q^2)_J}\;\tj{x_1}{x_2}{x_{12}}{a_1}{a_2}{a}^{\tpsi}_{J} \label{eq:psi_rot2}\\[14pt]
&\tj{x_2}{x_{12}^{-1}}{x_1^{-1}}{a_2}{-1-a}{-1-a_1}^{\tpi}_{J}
:=\frac{\tc_{x_{12},a}\,q^{-a-\frac12}x_{12}^{\frac12}}{F_1(x_1^{-1},x_{12},-J-1)}\;\tj{x_1^{-1}}{x_{12}}{x_2}{-1-a_1}{a}{a_2}^{\tpsi}_{-J-1}\notag\\[6pt]
&\qquad=\frac{\tc_{x_{12},a}\,q^{-a-\frac12}x_{12}^{\frac12}\;\cdot\;\tc_{x_1,a_1}^{\,-1}\,q^{a_1+\frac12}x_1^{-\frac12}}{F_2(x_1,x_2,J)\;F_1(x_1^{-1},x_{12},-J-1)}\;\tj{x_1}{x_2}{x_{12}}{a_1}{a_2}{a}^{\tpi}_{J}\notag\\[6pt]
&\qquad=-\,q^{\,a^2-a_1^2}\,x_{12}^{\,J-a}\,x_1^{\,a_1+J}\;\frac{(x_1^{-2}q^2;q^2)_J}{(x_{12}^{2}q^2;q^2)_J}\;\tj{x_1}{x_2}{x_{12}}{a_1}{a_2}{a}^{\tpi}_{J} \label{eq:pi_rot2}
\end{align}
The identities we used are
\begin{gather*}
F_1(x_1,x_2,J)\,F_2(x_{12},x_2^{-1},-J-1)=\frac{x_{12}-x_{12}^{-1}}{x_2-x_2^{-1}}\;(x_2x_{12})^{J}\;\frac{(x_2^{-2}q^2;q^2)_J}{(x_{12}^{2}q^2;q^2)_J}\,,\\[6pt]
F_2(x_1,x_2,J)\,F_1(x_1^{-1},x_{12},-J-1)=-\,(x_1x_{12})^{-J}\;\frac{(x_{12}^{2}q^2;q^2)_J}{(x_1^{-2}q^2;q^2)_J}\,.
\end{gather*}
Graphically,
\begin{equation}
    \tag{\ref{eq:psi_rot2}}
    \tikzdiag[yscale=-2]{
    \draw[bstdhl] (0,1) ..controls (-0.5,1.25) and (-1,1.25) .. (-1,0);
\draw[bstdhl,midarrow=0.5] (0,1)node[black,below=2mm,right=0.5mm]{\small $(x_{12},a_{12})$} --(1,0.5)  ;
\draw[midarrowr=0.5,bstdhl](2,1) node[black,right]{\small $(x_{2},a_2)$}  --(1,0.5);
\draw[midarrow=0.5, bstdhl](1,0.5) node[black,tikzdot]{} --(1,0) node[black,above]{\small $(x_{1},a_{1})$};
} \quad := \quad F_2(x_{12},x_2^{-1},-J-1) \cdot \tikzdiag[yscale=2]{
\draw[bstdhl,midarrow=0.5] (0,1)node[black, above]{\small $(x_{12},a_{12})$} --(1,0.5)  ;
\draw[midarrowr=0.5,bstdhl](2,1) node[black,above]{\small $(x_{1},a_{1})$}  --(1,0.5) ;
\draw[midarrow=0.5, bstdhl](1,0.5) node[black,tikzdot]{} --(1,0) node[black,below]{\small $(x_{2},a_{2})$};
}
\end{equation}
\begin{equation}
    \tag{\ref{eq:pi_rot2}}
    \tikzdiag[yscale=2]{
    \draw[bstdhl] (2,1) ..controls (2.5,1.25) and (3,1.25) .. (3,0);
\draw[bstdhl,midarrow=0.5] (0,1)node[black,left]{\small $(x_{1},a_1)$} --(1,0.5)  ;
\draw[midarrowr=0.5,bstdhl](2,1) node[black,above=2mm,left=0.5mm]{\small $(x_{12},a_{12})$}  --(1,0.5) ;
\draw[midarrowr=0.5, bstdhl](1,0.5) node[black,tikzdot]{} --(1,0) node[black,below]{\small $(x_{2},a_{2})$};
} \quad := \quad F_1(x_1^{-1},x_{12},-J-1) \cdot \tikzdiag[yscale=-2]{
\draw[bstdhl,midarrow=0.5] (0,1)node[black,below]{\small $(x_{2},a_2)$} --(1,0.5)  ;
\draw[midarrowr=0.5,bstdhl](2,1) node[black,below]{\small $(x_{12},a_{12})$}  --(1,0.5);
\draw[midarrowr=0.5, bstdhl](1,0.5) node[black,tikzdot]{} --(1,0) node[black,above]{\small $(x_{1},a_{1})$};
}
\end{equation}

All the identities proved in \cite{solovyev2024infinite} hold for our inverted symbols as well. However, for the mixed regimes \eqref{eq: mixed_tensors1} and \eqref{eq: mixed_tensors2}, the relations become much more subtle, and only hold under certain conditions and in an appropriate sense. 

\subsubsection*{Completeness}

The completeness relation is given by
\begin{equation} \label{eq: completeness_3j}
    \sum_{J} \tj{x_1}{x_2}{x_{12}}{a_1}{a_2}{a}^{\tpsi}_{J} \tj{x_1}{x_2}{x_{12}}{a_1'}{a_2'}{a}^{\tpi}_{J}
    = \pm\,\delta_{a_1,a_1'}\,\delta_{a_2,a_2'}
\end{equation}

\begin{equation}
    \tag{\ref{eq: completeness_3j}}
    \Large{ \sum_J} \tikzdiag[yscale=-2,scale=0.8]{
\draw[bstdhl,midarrow=0.5] (0,1)node[black, below]{\small $(x_{1},a_1)$} --(1,0.5)  ;
\draw[midarrow=0.5,bstdhl](2,1) node[black,below]{\small $(x_{2},a_2)$}  --(1,0.5);
\draw[midarrow=0.5, bstdhl](1,0.5) node[black,tikzdot]{} --(1,-0.5) node[black,right, pos=0.5]{ $J$};
\draw[bstdhl,midarrowr=0.5] (2,-1) node[above,black]{\small $(x_2,a_2')$}--(1,-0.5);
\draw[bstdhl,midarrowr=0.5] (0,-1) node[above,black]{\small $(x_1,a_1')$}--(1,-0.5) node[black,tikzdot]{};
} \quad = \quad \pm\,\delta_{a_1,a_1'} \delta_{a_2,a_2'}\quad \tikzdiagh[yscale=2,scale=0.8]{-2mm}{
\draw[bstdhl,midarrow=0.5] (0,0) node[black,below]{\small $(x_1,a_1)$}--(0,2);
\draw[bstdhl,midarrow=0.5] (2,0) node[black,below]{\small $(x_2,a_2)$}--(2,2);
}
\end{equation}
Here, the sign is $+$ if it is in regime \eqref{eq: mixed_tensors2}, and $-$ if in regime \eqref{eq: mixed_tensors1}. 
In order to make sense of this relation, we split the formula into 3 meanings of the equality `=', 
\begin{itemize}
    \item If $a_1,a_2 \geq0$, then the sum is over $J\geq0$, the sign is $+$, and the equality holds in the field of rational functions in $x$ and $q$. 
    \item If $a_1<0$ and $a_2\geq0$, the equality holds as a $q$-series expansion ($|q|<1$). Either the sum is over $J < 0$ with $a \geq 0$ and the sign is $+$, or the sum is over $J \geq 0$ with $a < 0$ and the sign is $-$. 
    \item If $a_1\geq 0$ and $a_2<0$, the equality holds as a $\frac{1}{q}$-series expansion ($|q|>1$). Either the sum is over $J < 0$ with $a \geq 0$ and the sign is $+$, or the sum is over $J \geq 0$ with $a < 0$ and the sign is $-$. 
\end{itemize}

\begin{rem} Let us make a remark on regimes \eqref{eq: mixed_tensors2} and \eqref{eq: mixed_tensors1}, where one strand of $a_1$ or $a_2$ is inverted. 

Under $q$-series expansion, that is $|q| < 1$, \eqref{eq: Casimir_matrix} and \eqref{eq: D_n} shows that as $a_1\to\infty$, $n\to\infty$, $D_n\to0$, and $T_n\to1$, while as $a_1\to-\infty$, $n\to-\infty$, $D_n\to-\infty$, and $T_n\to+\infty$.
When $a_1$ is inverted, the asymptotic limit is $a_1\to-\infty$. Since $0<|q|<1$,
\begin{equation*}
D_n\sim-\frac{x_2}{x_1}\,q^{4n+1}(1+q^{2}),\qquad
T_n\sim\frac{x_2}{x_1}\,q^{4n+4},\qquad
T_{n-1}\sim\frac{x_2}{x_1}\,q^{4n},
\end{equation*}
so
\begin{equation*}
\psi_{n-1}+q^{4}\,\psi_{n+1}-q\,(1+q^{2})\,\psi_n\simeq0 .
\end{equation*}
With $m=-1-n$,
\begin{equation*}
\psi_{m+1}+q^{4}\,\psi_{m-1}-q\,(1+q^{2})\,\psi_m\simeq0
\quad\Longrightarrow\quad
\psi_m\sim A\,q^{m}+B\,q^{3m} .
\end{equation*}
However, when $a_2$ is inverted, the asymptotic limit is $a_1\to\infty$; $D_n\to0$ and $T_n\to1$, so far along the row the symmetric matrix becomes
\begin{equation*}
C_{\mathrm{symmetric}}\to\begin{pmatrix}
\ddots & \vdots & \vdots & \vdots & \\
\cdots & 0 & 1 & 0 & \cdots\\
\cdots & 1 & 0 & 1 & \cdots\\
\cdots & 0 & 1 & 0 & \cdots\\
 & \vdots & \vdots & \vdots & \ddots
\end{pmatrix}
\quad\Longrightarrow\quad
\psi_{n-1}+\psi_{n+1}=c\,\psi_n ,
\end{equation*}
The equation $\psi_{n-1}+\psi_{n+1}=c\,\psi_n$ can be solved by $\psi_n=e^{\pm ikn}$ with $c=e^{ik}+e^{-ik}=2\cos k$. These solutions are bounded but not normalizable, so every $c\in[-2,2]$ belongs to the spectrum.

This continuous set means the fused states when $a_2$ is inverted can not be complete under $q$-series expansion. Although the Casimir matrix itself and its spectrum do not depend on $J$, each $3j$ symbol has particular eigenvalues $c_J$ that are determined by the highest/lowest weight. Since $J$ is an integer, the $c_J$ form a discrete set and it can never be continuous. So when $a_2$ is inverted the sum over $J$ in \eqref{eq: completeness_3j} cannot produce $\pm \delta_{a_1,a_1'}\delta_{a_2,a_2'}$, and completeness fails. This argument uses only the Casimir matrix on a row $a_1 + a_2 = \mathrm{const}$, which does not depend on $J$, so it is the same for the regimes \eqref{eq: mixed_tensors2} and \eqref{eq: mixed_tensors1}. Under the $\frac{1}{q}$-series expansion, the situation flips and the completeness holds for $a_2$ inverted only. 

\end{rem}

\subsubsection*{Orthogonality}
The orthogonality is given by
\begin{align} \label{eq: orthogonality_3j}
    \sum_{a_1,a_2} \tj{x_1}{x_2}{x'_{12}}{a_1}{a_2}{a'}^{\tpi} \tj{x_1}{x_2}{x_{12}}{a_1}{a_2}{a}^{\tpsi} = \pm\,\delta_{J,J'} 
\end{align}

\begin{equation}
    \tag{\ref{eq: orthogonality_3j}}
    \Large{ \sum_{a_1,a_2} } \tikzdiag[scale=2]{
    \draw[bstdhl, midarrow=0.5] (0.5,0.5) -- (0.5,1) node[black, pos=1, above]{\small $(x_{12}',a')$};
    \draw[bstdhl, midarrow=0.5] (0.5,-1)--(0.5,-0.5) node[black, pos=0, below]{\small $(x_{12},a)$};
    \draw[bstdhl, midarrow=0.5] (0.5,-0.5)..controls (0,-0.5) and (0,0.5) ..(0.5,.5) node[black, pos=0.5, left]{\small $(x_1,a_1)$};
    \draw[bstdhl, midarrow=0.5] (0.5,-0.5)..controls (1,-0.5) and (1,0.5) ..(0.5,.5) node[black, tikzdot, pos=0]{}  node[black, tikzdot, pos=1]{} node[black, pos=0.5, right]{\small $(x_2,a_2)$};
    } \quad =\quad \pm\,\delta_{J,J'} \tikzdiagh[yscale=2,scale=0.8]{-2mm}{
\draw[bstdhl,midarrow=0.5] (0,0) node[black,below]{\small $(x_{12},a)$}--(0,2);}
\end{equation}
The sum is always $0$ if $J\neq J'$. Otherwise, the equality here has three meanings. Let $x_{12} = x_1x_2\,q^{-2J-1}$, $x'_{12} = x_1x_2\,q^{-2J'-1}$ and
\begin{equation} \label{eq: q_star}
    q_* := |x_1 x_2|^{1/(J+J'+1)} .
\end{equation}
\begin{itemize}
    \item If $a_1, a_2 \geq 0$, then $J, J' \geq 0$, the sum is finite, and the equality holds in the field of rational functions in $x$ and $q$.
    \item If $a_1 < 0$ and $a_2 \geq 0$, the equality holds for $1 < |q| < q_*$. Either $J, J' < 0$ with $a \geq 0$, the sign is $+$ and the range $|x_{12}\,x'_{12}| < 1$, or $J, J' \geq 0$ with $a < 0$, the sign is $-$ and this range is $|x_{12}\,x'_{12}| > 1$.
    \item If $a_1 \geq 0$ and $a_2 < 0$, the equality holds for $q_* < |q| < 1$. Either $J, J' < 0$ with $a \geq 0$, the sign is $+$ and the range is $|x_{12}\,x'_{12}| > 1$, or $J, J' \geq 0$ with $a < 0$, the sign is $-$ and this range is $|x_{12}\,x'_{12}| < 1$. 
\end{itemize}

In general, however, the orthogonality relation does not hold in a sensible way, as may be expected from the representation theory of quantum groups. 

\begin{rem}
Let us prove the last case. Write $\psi_n=\psi_{J,n}$ and $\pi_n=\pi_{J',n}$. The Casimir eigenvector equations are
\begin{equation*}
T_{n-1}\,\psi_{n-1}+D_n\,\psi_n+T_n\,\psi_{n+1}=c_J\,\psi_n,\\
T_{n-1}\,\pi_{n-1}+D_n\,\pi_n+T_n\,\pi_{n+1}=c_{J'}\,\pi_n.
\end{equation*}
Combining the equations gives
\begin{equation*}
(c_J-c_{J'})\,\psi_n\pi_n
=T_{n-1}\bigl(\psi_{n-1}\pi_n-\pi_{n-1}\psi_n\bigr)+T_n\bigl(\psi_{n+1}\pi_n-\pi_{n+1}\psi_n\bigr) .
\end{equation*}
Define $B_n=T_n\bigl(\pi_n\psi_{n+1}-\pi_{n+1}\psi_n\bigr)$, the equation becomes
\begin{equation*}
(c_J-c_{J'})\,\psi_n\pi_n=B_n-B_{n-1} .
\end{equation*}
Summing over all states and take $N\to\infty$
\begin{equation*}
(c_J-c_{J'})\sum_{n=0}^{N}\psi_n\pi_n=B_N-B_{-1} .
\end{equation*}
Since there is no state before the first state $|0\rangle$, $B_{-1}=0$ and
\begin{equation}
\sum_{n=0}^{N}\psi_n\pi_n=\frac{B_N}{c_J-c_{J'}} .
\end{equation}
If $B_N=0$, the states are orthogonal; if $B_N\neq0$, they are not.

When $a_1$ is inverted, the same identity holds on the row $n = -1, -2, \dots$, with $m = -1-n$ in place of $n$. There $T_N \to \infty$ and the general solution is $\psi_m \sim A\,q^m + B\,q^{3m}$. Under this condition $B_N$ is not zero. For example, with $\psi_N = q^N$, $\pi_N = q^{3N}$ and $T_N \sim q^{-4N}$ (here $N = m$),
\begin{equation*}
B_N\sim q^{-4N}\bigl[q^{3N}q^{N+1}-q^{3(N+1)}q^{N}\bigr]
=q^{-4N}q^{4N}\,(q-q^{3})=q-q^{3}\neq0 .
\end{equation*}

Therefore the states are not orthogonal. However, when $a_2$ is inverted, $D_N \to 0$ and $T_N \to 1$, so far along the row $\psi_{n-1} + \psi_{n+1} = c\,\psi_n$, and in regime \eqref{eq: mixed_tensors2} the fused vectors are the solutions $\psi_n \sim x_{12}(J)^{-n}$ and $\pi_n \sim x_{12}(J')^{-n}$. Then
\begin{align*}
B_N&\sim x_{12}(J')^{-N}\,x_{12}(J)^{-(N+1)}-x_{12}(J')^{-(N+1)}\,x_{12}(J)^{-N}\\
&=\bigl(x_{12}(J')\,x_{12}(J)\bigr)^{-N}\Bigl(\frac{1}{x_{12}(J)}-\frac{1}{x_{12}(J')}\Bigr)
\end{align*}
So, when $|x_{12}(J')\,x_{12}(J)| > 1$,
\begin{equation*}
\bigl(x_{12}(J')\,x_{12}(J)\bigr)^{-N}\to0,\qquad B_N\to0 :\qquad\text{orthogonality holds.}
\end{equation*}
When $|x_{12}(J')\,x_{12}(J)| < 1$,
\begin{equation*}
\bigl(x_{12}(J')\,x_{12}(J)\bigr)^{-N}\to\infty,\qquad B_N\to\infty :\qquad\text{orthogonality fails.}
\end{equation*}
This is a condition on $q$. Since $x_{12}(J) = x_1x_2\,q^{-2J-1}$,
\begin{equation*}
    |x_{12}(J)\, x_{12}(J')| = |x_1x_2|^2\, |q|^{-2(J+J'+1)} ,
\end{equation*}
and $J+J'+1 < 0$ in regime \eqref{eq: mixed_tensors2}. So the condition for orthogonality to be true under $J, J' \leq -1$ is
\begin{equation*}
    |x_{12}(J)\, x_{12}(J')| > 1 \iff |q|^{-(J+J'+1)} > |x_1x_2|^{-1} \iff |q| > |x_1x_2|^{1/(J+J'+1)} = q_* ,
\end{equation*}
and for $J = J'$
\begin{equation*}
    |x_{12}(J)| > 1 \iff |q| > |x_1x_2|^{1/(2J+1)} .
\end{equation*}
This is the range $q_* < |q| < 1$ of the last case. For $J = J'$ the terms of the sum behave like $x_{12}(J)^{-2n}$, so the sum converges in the same range, and its value is $1$.\\
Similarly, in regime \eqref{eq: mixed_tensors1}, the fused vectors are $\psi_n \sim x_{12}(J)^{n}$ and $\pi_n \sim x_{12}(J')^{n}$, and
\begin{equation*}
\begin{aligned}
    B_N &\sim x_{12}(J')^{N} x_{12}(J)^{N+1} - x_{12}(J')^{N+1} x_{12}(J)^{N} \\
        &= \big( x_{12}(J')\, x_{12}(J) \big)^{N} \big( x_{12}(J) - x_{12}(J') \big) .
\end{aligned}
\end{equation*}
The condition for orthogonality to hold is, now with $J+J'+1 > 0$,
\begin{equation*}
    |x_{12}(J)\, x_{12}(J')| < 1 \iff |q|^{\,J+J'+1} > |x_1x_2| \iff |q| > |x_1x_2|^{1/(J+J'+1)} = q_* ,
\end{equation*}
and for $J = J'$
\begin{equation*}
    |x_{12}(J)| < 1 \iff |q| > |x_1x_2|^{1/(2J+1)} .
\end{equation*}
So the range is again $q_* < |q| < 1$. In this regime the value of the sum for $J = J'$ is $-1$, so the right-hand side is $-\delta_{J,J'}$.

Thus, the orthogonality condition is only true in a range of $q$ for $a_2$ inverted cases. The reason for this partial fulfillment when $a_2$ is inverted is that outside this range at least one of the two eigenvectors leaves the Hilbert space. To stay inside the Hilbert space, $\langle\psi|\psi\rangle = \sum_{n=0}^{\infty} |\psi_n|^2 < \infty$, and this is only true when $|x_{12}| > 1$ in regime \eqref{eq: mixed_tensors2} and when $|x_{12}| < 1$ in regime \eqref{eq: mixed_tensors1}. In both regimes this is $|q| > |x_1x_2|^{1/(2J+1)}$, which is $q_* < |q|$ for $J = J'$. The range depends on $J + J'$: $q_* \to 1$ as $|J+J'| \to \infty$, so for a fixed $q$ only finitely many pairs $J, J'$ are inside it.

For $|q| > 1$ the two ends of the row exchange their roles: $T_n \to 1$ on the side where $a_1$ is inverted and $T_n \to \infty$ on the side where $a_2$ is inverted. So now $B_N \neq 0$ when $a_2$ is inverted, and when $a_1$ is inverted the same computation gives $|x_{12}(J)\,x_{12}(J')| < 1$ in regime \eqref{eq: mixed_tensors2} and $> 1$ in regime \eqref{eq: mixed_tensors1}, which is $|q| < q_*$ in both regimes.
\end{rem}

\subsubsection*{Braiding Eigenoperator Relation}
One of the properties of quantum 3j-symbols, which we use many times throughout the paper, is how they behave under braiding by the inverted R-matrices \eqref{eq: inverted_Rmatrix}. Indeed, they obey eigenoperator equations, 
\begin{align} \label{eq: Rinv_braiding3j}
    \sum_{a_1,a_2} (R^{-1}_{x_1,x_2})^{a_2',a_1'}_{a_1,a_2} \tj{x_1}{x_2}{x_{12}}{a_1}{a_2}{a}^{\tpsi} = (-1)^J q^{-J(J+1)} x_1^{J} x_2^{J} \tj{x_2}{x_1}{x_{12}}{a_2'}{a_1'}{a}^{\tpsi}
\end{align}
\begin{align} \label{eq: R_braiding3j}
    \sum_{a_1,a_2} (R_{x_1,x_2})^{a_2',a_1'}_{a_1,a_2} \tj{x_1}{x_2}{x_{12}}{a_1}{a_2}{a}^{\tpsi} = (-1)^J q^{J(J+1)} x_1^{-J} x_2^{-J} \tj{x_2}{x_1}{x_{12}}{a_2'}{a_1'}{a}^{\tpsi}
\end{align}

\begin{equation}
    \tag{\ref{eq: Rinv_braiding3j}}
    \tikzdiag[yscale=2]{
\draw[midarrow=0.95,bstdhl] (1,0.5) ..controls (0,.75) and (0,1.25) .. (2,1.5) node[black, above]{\small $(x_1,a_1')$};
\draw[midarrow=0.95,bstdhl] (1,0.5) ..controls (2,0.75) and (2,1.25) .. (0,1.5) node[black, above]{\small $(x_2,a_2')$};
\draw[midarrowr=0.5,bstdhl](1,0.5) node[black,tikzdot]{} --(1,0) node[black,below]{$(x_{12},a)$};
} \quad = \quad (-1)^J q^{-J(J+1)}x_1^{J} x_2^{J} \quad \tikzdiag[yscale=2]{
\draw[bstdhl,midarrowr=0.5] (0,1)node[black, above]{\small $(x_{2},a_2')$} --(1,0.5)  ;
\draw[midarrowr=0.5,bstdhl](2,1) node[black,above]{$(x_{1},a_1')$}  --(1,0.5) ;
\draw[midarrowr=0.5, bstdhl](1,0.5) node[black,tikzdot]{} --(1,0) node[black,below]{$(x_{12},a)$};
} 
\end{equation}

\begin{equation}
    \tag{\ref{eq: Rinv_braiding3j}}
    \tikzdiag[yscale=2]{
\draw[midarrow=0.95,bstdhl] (1,0.5) ..controls (2,0.75) and (2,1.25) .. (0,1.5) node[black, above]{\small $(x_2,a_2')$};
\draw[midarrow=0.95,bstdhl] (1,0.5) ..controls (0,.75) and (0,1.25) .. (2,1.5) node[black, above]{\small $(x_1,a_1')$};
\draw[midarrowr=0.5,bstdhl](1,0.5) node[black,tikzdot]{} --(1,0) node[black,below]{$(x_{12},a)$};
} \quad = \quad (-1)^J q^{J(J+1)}x_1^{-J} x_2^{-J} \quad \tikzdiag[yscale=2]{
\draw[bstdhl,midarrowr=0.5] (0,1)node[black, above]{\small $(x_{2},a_2')$} --(1,0.5)  ;
\draw[midarrowr=0.5,bstdhl](2,1) node[black,above]{$(x_{1},a_1')$}  --(1,0.5) ;
\draw[midarrowr=0.5, bstdhl](1,0.5) node[black,tikzdot]{} --(1,0) node[black,below]{$(x_{12},a)$};
} 
\end{equation}

Above, the relations hold as $q$-series identities for all allowed domains of the inverted R-matrix, so long as one sums over the appropriate values of $a_1,a_2$. The analogous relations hold for the projection quantum 3j symbol $\tpi$.
\subsubsection*{Strand Slide Relation}
Below, we only label the states of the incoming/outgoing strands as their holonomies are understood. The states being summed over are the internal states in each diagram. 
\begin{align}\label{eq: strand_slide}
    \sum_{a_1,a_2,a_3''} (R_{x_2,x_3})^{a_3'',a_2'}_{a_2,a_3} \cdot (R_{x_{12},x_3})^{a_3',a_1'}_{a_1,a_3''} \cdot \tj{x_1}{x_2}{x_{12}}{a_1}{a_2}{a'}^{\tpsi} = \sum_a (R_{x_{12},x_3})^{a_3', a}_{a',a_3} \tj{x_1}{x_2}{x_{12}}{a_1'}{a_2'}{a}
\end{align}
\begin{equation}
    \tag{\ref{eq: strand_slide}}
    \tikzdiag[yscale=3]{
    \draw[bstdhl,midarrow=0.9] (2,0) ..controls (2,1) and (-1,0.75) ..(-1,1) node[black, pos=0,below]{\small $a_3$} node[black, pos=1,above]{\small $a_3'$};
\draw[bstdhl,midarrowr=0.5] (0,1)node[black, above]{\small $a_1'$} --(1,0.5)  ;
\draw[midarrowr=0.5,bstdhl](2,1) node[black,above]{$a_2'$}  --(1,0.5) ;
\draw[midarrowr=0.5, bstdhl](1,0.5) node[black,tikzdot]{} --(1,0) node[black,below]{$a'$};
} \quad = \quad \tikzdiag[yscale=3]{
    \draw[bstdhl,midarrow=0.9] (2,0) ..controls (2,0.25) and (-1,0.25) ..(-1,1) node[black, pos=0,below]{\small $a_3$} node[black, pos=1,above]{\small $a_3'$};
\draw[bstdhl,midarrowr=0.5] (0,1)node[black, above]{\small $a_1'$} --(1,0.5)  ;
\draw[midarrowr=0.5,bstdhl](2,1) node[black,above]{$a_2'$}  --(1,0.5) ;
\draw[midarrowr=0.5, bstdhl](1,0.5) node[black,tikzdot]{} --(1,0) node[black,below]{$a'$};
}\end{equation}
Again, the relation holds for all permissible domains of the inverted R-matrices. The analogous relation for negative crossings holds as well as the $\tpi$ analogue.

\subsection{Examples}
\begin{figure}[h]
\centering
\includegraphics[width=0.4\textwidth]{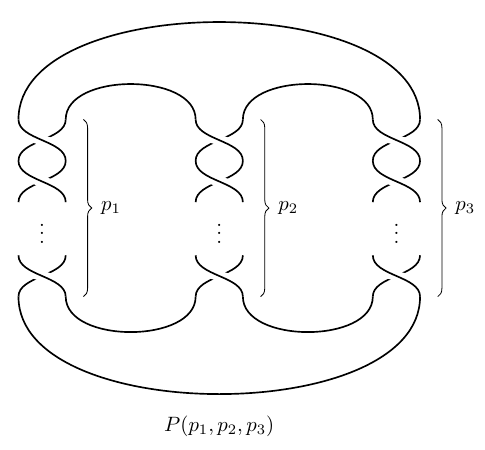}
\caption{The $P(p_1,p_2,p_3)$ pretzel knot. Here, $p_i$ is the number of half-twists. If $p_i$ is positive, they are right-hand twists and if $p_i$ is negative they are left-hand twists.}
\label{3_strand_pretzel}
\end{figure}

Let $p_1,p_2, p_3$ be odd integers. We will consider the family of pretzel knots depicted in Fig. \ref{3_strand_pretzel} below and denoted $P(p_1,p_2,p_3)$. 

The sign diagram we consider is such that the bottom strands are labeled $-$ and the top strands are labeled $+$. We also open the bottommost strand. After dividing into elementary fragments and doing the state sum, we find, 

$$F^-_{P(p_1,p_2,p_3)} (x,q) = (x-x^{-1})\underset{a_4,a_5,a_6\geq0}{\underset{a_3,a_2<0}{\sum_{J_1,J_2,J_3 <0}}}(-1)^{\sum_i p_i J_i} q^{\sum_i p_i J_i (J_i+1)} \frac{\tilde c_{a_4} \tilde c_{a_5}\tilde c_{a_6}}{\tilde c_{a_1}\tilde c_{a_2}\tilde c_{a_3}} q^{a_5+a_4+a_1 -a_6 -a_2 -a_3}$$
$$\times \begin{bmatrix}
    x^{-1} &x&J_1\\
    a_1^*&a_2&*
\end{bmatrix}^{\tilde \pi} \begin{bmatrix}
    x &x^{-1}&J_1\\
    a_6&a_4^*&*
\end{bmatrix}^{\tilde \psi} 
\begin{bmatrix}
    x^{-1} &x&J_2\\
    a_2^*&a_3&*
\end{bmatrix}^{\tilde \pi} \begin{bmatrix}
    x &x^{-1}&J_2\\
    a_4&a_5^*&*
\end{bmatrix}^{\tilde \psi} 
\begin{bmatrix}
    x^{-1} &x&J_3\\
    a_3^*&a_1&*
\end{bmatrix}^{\tilde \pi} \begin{bmatrix}
    x &x^{-1}&J_3\\
    a_5&a_6^*&*
\end{bmatrix}^{\tilde \psi}  $$

\color{purple}$\mathbf{P(-1,-1,-1):}$ \color{black}  The first check we can do on the above formula is to set $p_1=p_2=p_3 = -1$, and we should recover $F_{3^r_1}(x,q)$, since $P(-1,-1,-1) = 3^r_1$. Indeed we find that sum stabilizes to, 
$$F^-_{P(-1,-1,-1)} (x,q) = q^2(x^{-1} - q^2 x^{-5} - q^4 x^{-7} + q^{10} x^{-11} + q^{14} x^{-13} - q^{24} x^{-17} + ...)$$

\color{purple}$\mathbf{P(-1,-1,3):}$ \color{black}  Similarly, when $(p_1,p_2,p_3) = (-1,-1,3)$, the above expression expectedly converges to $F_{4_1}(x,q)$, 
$$F^-_{P(-1,-1,3)}(x,q) = x^{-1} +2x^{-3} +x^{-5} (3 + q^{-2} + q^2)+ x^{-7} (5 + 2q^{-4} + 2q^{-2} + 2 q^2 + 2 q^4)+\cdots$$

\color{purple}$\mathbf{P(-1,-1,5):}$ \color{black} Now, let move to the more interesting example of $P(-1,-1,5) = 6_1$, which is non-fibered. The Alexander polynomial of this family is given by, 
$$\Delta_{P(p_1,p_2,p_3)}(t) =\frac{1}{4} p_1 p_2 t^2+\frac{1}{4} p_1 p_3 t^2+\frac{1}{4} p_2 p_3 t^2-\frac{1}{2} p_1 p_2 t-\frac{1}{2} p_1 p_3 t-\frac{1}{2} p_2 p_3 t+\frac{p_1 p_2}{4}+\frac{p_1
   p_3}{4}+\frac{p_2 p_3}{4}+\frac{t^2}{4}+\frac{t}{2}+\frac{1}{4}$$
so that when $(p_1,p_2,p_3) = (-1,-1,5)$, coefficients of $F_K$ should be $q$-series as opposed to polynomials in $q$. Indeed, we find, 
$$F^-_{P(-1,-1,5)}(x,q) = x^{-1} (-1+q^2-q^6+q^{12}-q^{20}+O\left(q^{21}\right)) + x^{-3}(-1+q^2-q^4-q^6+q^8+q^{10}+O\left(q^{12}\right))+... $$
Let us do a surgery check. Notice that $(-1,-1,2p_3+1) = K_{p_3,-1} = Bor_{-\frac{1}{p_3}, +1}$. Where $K_{p,q}$ denotes the family of double twist knots and $Bor$ denotes the Borromean rings. One can easily deduce then, that, 
$$S^3_{-1}(P(-1,-1,2p_3+1)) \cong S^3_{-\frac{1}{p_3}}(4_1)$$
For our example above, then, it is appropiate to compute $-\frac{1}{2}$-surgery on $4_1$, 
$$\mathcal{L}_{-\frac{1}{2}}\bigg( (x^{\frac{1}{4}}-x^{-\frac{1}{4}}) F_{4_1}(x,q) \bigg) = 1-q+2 q^3-2 q^6+q^9+3 q^{10}+q^{11} + ...$$

And compare it with $-1$-surgery on $6_1$, 
$$\mathcal{L}_{-1}\bigg( (x^{\frac{1}{2}}-x^{-\frac{1}{2}}) F_{P(-1,-1,5)}(x,q) \bigg) = 1-q+2 q^3-2 q^6+q^9+3 q^{10}+q^{11} + ...$$

So indeed, our formula gives the correct $F_{P(-1,-1,5)}(x,q)$ series. It is worth remarking here that the $+1$-surgery formula of Park actually fails here, but our state sum is able to get the correct result. \\ \\
\color{purple}$\mathbf{P(1,1,5):}$ \color{black} Another non-fibered example is realized by $P(1,1,5) = 7_2$. We calculate, 

$$F^-_{P(1,1,5)}(x,q) = $$
$$\frac{O(q^{31})+q^{30}-q^{14}+q^8+\frac{1}{q^2}-1}{x}+\frac{O(q^{31})+q^{30}-q^{28}-q^{26}-q^{16}-q^{14}+q^{
   12}+q^{10}+q^8-q^6+\frac{1}{q^2}-1}{x^3}+O(x^{-5})$$

A simple surgery check is given by $S^3_{-\frac{1}{3}}(3^l_1) = S^3_{-1}(P(1,1,5))$. And indeed, we find, 
$$\mathcal{L}_{-1}\bigg( (x^{\frac{1}{2}}-x^{-\frac{1}{2}}) F_{P(1,1,5)}(x,q) \bigg) = \mathcal{L}_{-\frac{1}{3}}\bigg( (x^{\frac{1}{6}}-x^{-\frac{1}{6}}) F_{3_1^l}(x,q) \bigg) = -1+q+q^{15}+... $$
\\ \\

We can generalize the previous example to the family $P(p_1,p_2,...,p_n)$ for $n$ an odd positive integer and $p_i$ odd. The result is, 

$$F^-_{P(p_1,p_2,...,p_n)}(x,q) = $$
$$(x-x^{-1})\underset{\mathbf{b} \in \Z^n_+}{\underset{\mathbf{a} \in \Z^n_-}{\sum_{\mathbf{J} \in \Z^n_-}}}(-1)^{\sum_i p_i J_i} q^{\sum_i p_i J_i (J_i+1)+2(a_1-b_1)} \prod^n_{i=1}\frac{\tilde c_{b_i}}{\tilde c_{a_i}}q^{b_i-a_i} \begin{bmatrix}
    x^{-1} &x&J_i\\
    a_i^*&a_{i+1}&*
\end{bmatrix}^{\tilde \pi} \begin{bmatrix}
    x &x^{-1}&J_i\\
    b_i&b_{i+1}^*&*
\end{bmatrix}^{\tilde \psi} $$

Above, the indices $i$ are taken modulo $n$ and we define $\Z_- = \{-1,-2,-3,...\}$ and $\Z_+ = \{0,1,2,...\}$. We also don't sum over $a_1$ and set it to $a_1=-1$ as a consequence of opening that strand. \\ \\

When $n$ is even, the above planar diagram becomes a 2 component link. We can easily adjust for this case by keeping track of the holonomies of each component and find a similar formula (not stated here). \\ \\
We can even write down an $x^{-1}$-series for when $p_1$ is an even integer. In this case, we have, 

$$F^-_{P(p_1,p_2,...,p_n)}(x,q) = $$
$$(x-x^{-1})q^{-1}x\underset{a_i,b_i \in \Z^n_{(-1)^{i+1}}, i \neq1 }{\underset{a_1,b_1 \in \Z^n_-}{\sum_{\mathbf{J} \in \Z^n_-}}} x^{-\sum^n_{i=2}(-1)^{i}J_i }\prod^n_{i=1}\frac{\tilde c_{b_i}}{\tilde c_{a_i}}(-1)^{ p_i J_i} q^{ p_i J_i (J_i+1)+(-1)^i(a_i+b_i)} \cdot \begin{bmatrix}
    x^{-1} &x&J_1\\
    a_1&a^*_{2}&*
\end{bmatrix}^{\tilde \pi} \begin{bmatrix}
    x &x^{-1}&J_1\\
    b_1&b_{2}^*&*
\end{bmatrix}^{\tilde \psi} 
$$
$$\times \prod^n _{i=2} \begin{bmatrix}
    x^{(-1)^{i+1}} &x^{(-1)^{i+1}}&J_i\\
    a^{(-1)^{i+1}}_i&a^{(-1)^{i+1}}_{i+1}&*
\end{bmatrix}^{\tilde \pi} \begin{bmatrix}
    x^{(-1)^{i+1}} &x^{(-1)^{i+1}}&J_i\\
    b^{(-1)^{i+1}}_i&b^{(-1)^{i+1}}_{i+1}&*
\end{bmatrix}^{\tilde \psi} $$

Where we use the notation $a^{+1} =a$ and $a^{-1} = a^* = -1-a$. \\ \\
In the next sections, we will acquire a much simpler formula for the more general class of Montesinos knots. 
\section{Quantum 6j Symbols} \label{sec: q6j}

Write $x_i=q^{2\lambda_i+1}$ for $i=1,2,3$ and set
\[
J_{12}=\lambda_1+\lambda_2-\lambda_{12}\qquad J_{23}=\lambda_2+\lambda_3-\lambda_{23}\qquad N=\lambda_1+\lambda_2+\lambda_3-\lambda_{123}
\]
so that
\[
J_{12,3}=\lambda_{12}+\lambda_3-\lambda_{123}=N-J_{12}\qquad J_{1,23}=\lambda_1+\lambda_{23}-\lambda_{123}=N-J_{23}.
\]
$J_{12}$ is the fusion label of the strands $(1,2)$, $J_{23}$ of the strands $(2,3)$ and $N$ is for the total label. The colours are therefore
\begin{equation}
x_{12}=x_1x_2\,q^{-2J_{12}-1}\qquad x_{23}=x_2x_3\,q^{-2J_{23}-1}\qquad x_{123}=x_1x_2x_3\,q^{-2N-2}.
\end{equation}

In our conventions, the quantum $6j$-symbols are given by,
\begin{equation} \label{eq: q6jsymbol}
\begin{aligned}
&\sj{x_1}{x_2}{x_{12}}{x_3}{x_{123}}{x_{23}}
=(-1)^N\,x_2^{J_{12}+J_{23}-3N}\;\frac{(x_3^{-2}q^2;q^2)_{J_{12,3}}}
{(x_1^{-2}x_2^{-2}q^{2J_{12}+2};q^2)_{J_{12}}\;(x_{12}^{-2}x_3^{-2}q^{2J_{12,3}+2};q^2)_{J_{12,3}}}\\[6pt]
&\quad\times\frac{1}{(x_3^{-2}q^2;q^2)_{J_{23}}\;(x_{23}^{-2}q^2;q^2)_{J_{1,23}}}\;
\sum_{z}\;\qbinom{J_{12}}{z}_q\qbinom{J_{12,3}}{J_{23}-z}_q\;(x_1x_3)^{2z-2N}\\[6pt]
&\quad\times q^{\,3N^2+4N-J_{12}-J_{23}-2(N+1)z}\;(x_{123}^{2}q^2;q^2)_{N-z}\;(x_2^{-2}q^{2J_{23}+2};q^2)_{J_{12}-z}\\[6pt]
&\quad\times(x_1^{-2}q^{2J_{1,23}+2};q^2)_{z}\;(x_3^{-2}q^{2J_{12,3}+2};q^2)_{z}
\end{aligned}\;
\end{equation}
When $J_{12},J_{23},J_{12,3},J_{1,23}$ are all $\ge0$, the recoupling contains purely positive modules which has the range of
\[
\max\{0,\,J_{12}+J_{23}-N\}\;\le\; z\;\le\;\min\{J_{12},\,J_{23}\}.
\]
See the Appendix for a brief derivation of this starting with the expression given in \cite{solovyev2024infinite}. To find the allowed actual weights in the inverted regime, we must avoid poles in our calculation created by the pure powers of $q$
\[
(q^2;q^2)_{-n}=\frac{1}{(q^{2-2n};q^2)_n}=\frac{1}{(\cdots)(1-q^{-2})(1-q^{0})}=\frac10\,
\]
so $[r]!$ has a pole for every $r<0$. This is another reason for packing all factorials into binomials, because then we can easily find the range when the binomials are nonzero (when in the positive regime or when the poles cancel each other)
\begin{equation}
\qbinom{J_{12}}{z}_q\neq0:\ \begin{cases}0\le z\le J_{12} & J_{12}\ge0\\ z\ge0\ \text{or}\ z\le J_{12} & J_{12}<0\end{cases}
\qquad
\qbinom{J_{12,3}}{J_{23}-z}_q\neq0:\ \begin{cases}J_{12}+J_{23}-N\le z\le J_{23} & J_{12,3}\ge0\\ z\le J_{23}\ \text{or}\ z\ge J_{12}+J_{23}-N & J_{12,3}<0.\end{cases}
\end{equation}
\begin{rem} We only need two kinds of $6j$ symbols for Montesinos, which are recouplings with fused states $J,J'\le-1$ (antiparallel channel) or $j\ge0$ (parallel channel). 
\begin{align}
\sj{x}{q^{-2J-1}}{x}{x}{x^2q^{-2j-1}}{x}&:\qquad
\begin{aligned}&J_{12}=J_{23}=-1-J\quad N=j-J-1\quad J_{12,3}=J_{1,23}=j\\ &\max\{0,\,-1-J-j\}\le z\le -1-J\end{aligned}\\[8pt]
\sj{x}{x^{-1}}{q^{-2J-1}}{x}{x}{q^{-2J'-1}}&:\qquad
\begin{aligned}&J_{12}=J\quad J_{23}=J^{\prime}\quad N=-1\quad J_{12,3}=-1-J\quad J_{1,23}=-1-J^{\prime}\\ &J+J^{\prime}+1\le z\le\min\{J,J^{\prime}\}.\end{aligned}
\end{align}
The first one is in the positive range. The second one has $J_{12},J_{23}<0$ and $J_{12,3},J_{1,23}\ge0$ and is in the inverted regime.
\end{rem}

\subsection{Properties of the \texorpdfstring{$6j$}{6j} Symbol}

The following properties of $6j$ symbols hold for all finite sums up to a sign. In our Section $5$, we only used \eqref{eq: 6j_triangle} in the calculation, which are all finite.  

\begin{align} \label{eq: 6j_triangle}
    \sum_{a_2,a_3,a_{12}} & \tj{x_2}{x_3}{x_{23}}{a_2}{a_3}{a_{23}}^{\tpi} \tj{x_{12}}{x_3}{x_{123}}{a_{12}}{a_3}{a_{123}}^{\tpsi} \tj{x_1}{x_2}{x_{12}}{a_1}{a_2}{a_{12}}^{\tpsi} \nonumber \\
    &= \sj{x_1}{x_2}{x_{12}}{x_3}{x_{123}}{x_{23}} \tj{x_1}{x_{23}}{x_{123}}{a_1}{a_{23}}{a_{123}}^{\tpsi}
\end{align}

\begin{equation}
    \tag{\ref{eq: 6j_triangle}}
    \Large{ \sum_{a_2,a_3,a_{12}} } \tikzdiag[scale=2]{
    \draw[bstdhl, midarrow=0.5] (0.5,-1) -- (0.5,-0.5) node[black, pos=0, below]{\small $(x_{123},a_{123})$};
    \draw[bstdhl, midarrow=0.5] (0.5,-0.5) -- (0.05,0) node[black, pos=0.5, left]{\small $(x_{12},a_{12})$};
    \draw[bstdhl, midarrow=0.5] (0.5,-0.5) -- (0.95,0.35) node[black, tikzdot, pos=0]{} node[black, pos=0.5, right]{\small $(x_3,a_3)$};
    \draw[bstdhl, midarrow=0.5] (0.05,0) -- (0.95,0.35) node[black, pos=0.5, above]{\small $(x_2,a_2)$};
    \draw[bstdhl, midarrow=0.5] (0.05,0) -- (-0.2,0.85) node[black, tikzdot, pos=0]{} node[black, pos=1, above]{\small $(x_1,a_1)$};
    \draw[bstdhl, midarrow=0.5] (0.95,0.35) -- (1.2,0.85) node[black, tikzdot, pos=0]{} node[black, pos=1, above]{\small $(x_{23},a_{23})$};
    } \quad =\quad \sj{x_1}{x_2}{x_{12}}{x_3}{x_{123}}{x_{23}} \tikzdiag[scale=2]{
    \draw[bstdhl, midarrow=0.5] (0.5,-0.6) -- (0.5,-0.1) node[black, pos=0, below]{\small $(x_{123},a_{123})$};
    \draw[bstdhl, midarrow=0.5] (0.5,-0.1) -- (0.1,0.4) node[black, pos=1, above]{\small $(x_1,a_1)$};
    \draw[bstdhl, midarrow=0.5] (0.5,-0.1) -- (0.9,0.4) node[black, tikzdot, pos=0]{} node[black, pos=1, above]{\small $(x_{23},a_{23})$};
    }
\end{equation}

\begin{align} \label{eq: 6j_recoupling}
    \sum_{a_{23}} & \tj{x_1}{x_{23}}{x_{123}}{a_1}{a_{23}}{a_{123}}^{\tpsi} \tj{x_2}{x_3}{x_{23}}{a_2}{a_3}{a_{23}}^{\tpsi} \nonumber \\
    &= \sum_{J_{12}} \sj{x_3}{x_2}{x_{23}}{x_1}{x_{123}}{x_{12}} \sum_{a_{12}} \tj{x_{12}}{x_3}{x_{123}}{a_{12}}{a_3}{a_{123}}^{\tpsi} \tj{x_1}{x_2}{x_{12}}{a_1}{a_2}{a_{12}}^{\tpsi}
\end{align}

\begin{equation}
    \tag{\ref{eq: 6j_recoupling}}
    \tikzdiag[scale=2]{
    \draw[bstdhl, midarrow=0.5] (0.5,-1) -- (0.5,-0.5) node[black, pos=0, below]{\small $(x_{123},a_{123})$};
    \draw[bstdhl, midarrow=0.5] (0.5,-0.5) -- (-0.25,0.6) node[black, pos=1, above]{\small $(x_1,a_1)$};
    \draw[bstdhl, midarrow=0.5] (0.5,-0.5) -- (0.875,0.05) node[black, tikzdot, pos=0]{} node[black, pos=0.5, right]{\small $(x_{23},a_{23})$};
    \draw[bstdhl, midarrow=0.5] (0.875,0.05) -- (0.5,0.6) node[black, pos=1, above]{\small $(x_2,a_2)$};
    \draw[bstdhl, midarrow=0.5] (0.875,0.05) -- (1.25,0.6) node[black, tikzdot, pos=0]{} node[black, pos=1, above]{\small $(x_3,a_3)$};
    } \quad =\quad \Large{ \sum_{J_{12}} } \sj{x_3}{x_2}{x_{23}}{x_1}{x_{123}}{x_{12}} \tikzdiag[scale=2]{
    \draw[bstdhl, midarrow=0.5] (0.5,-1) -- (0.5,-0.5) node[black, pos=0, below]{\small $(x_{123},a_{123})$};
    \draw[bstdhl, midarrow=0.5] (0.5,-0.5) -- (1.25,0.6) node[black, pos=1, above]{\small $(x_3,a_3)$};
    \draw[bstdhl, midarrow=0.5] (0.5,-0.5) -- (0.125,0.05) node[black, tikzdot, pos=0]{} node[black, pos=0.5, left]{\small $(x_{12},a_{12})$};
    \draw[bstdhl, midarrow=0.5] (0.125,0.05) -- (0.5,0.6) node[black, pos=1, above]{\small $(x_2,a_2)$};
    \draw[bstdhl, midarrow=0.5] (0.125,0.05) -- (-0.25,0.6) node[black, tikzdot, pos=0]{} node[black, pos=1, above]{\small $(x_1,a_1)$};
    }
\end{equation}

Identities \eqref{eq: 6j_triangle} and \eqref{eq: 6j_recoupling} hold for all finite sums, including some inverted cases. For infinite sums, in many cases, but not all, the identities hold either as $q$-series expansions or $\frac{1}{q}$-series expansions. 

\begin{align} \label{eq: 6j_braiding}
    \sum_{a_2',a_3',a_{13}} & (R_{x_3,x_2})^{a_2,a_3}_{a_3',a_2'} \tj{x_{13}}{x_2}{x_{123}}{a_{13}}{a_2'}{a_{123}}^{\tpsi} \tj{x_1}{x_3}{x_{13}}{a_1}{a_3'}{a_{13}}^{\tpsi} \nonumber \\
    &= \sum_{J_{12}} \Big(\frac{x_2}{q}\Big)^{-J_{13}} \frac{\Lambda_{J_{13,2}}(x_{13},x_2)}{\Lambda_{J_{12}}(x_1,x_2)} \sj{x_3}{x_1}{x_{13}}{x_2}{x_{123}}{x_{12}}\times \sum_{a_{12}} \tj{x_{12}}{x_3}{x_{123}}{a_{12}}{a_3}{a_{123}}^{\tpsi} \tj{x_1}{x_2}{x_{12}}{a_1}{a_2}{a_{12}}^{\tpsi}
\end{align}
where $\Lambda_J(x_1,x_2) = (-1)^J q^{J(J+1)} x_1^{-J} x_2^{-J}$ is the eigenvalue of $R_{x_1,x_2}$ on the fused channel $J$, $x_{13} = x_1 x_3 q^{-2J_{13}-1}$ with $J_{13} = \lambda_1+\lambda_3-\lambda_{13}$, and $J_{13,2} = N - J_{13}$.
\begin{equation}
    \tag{\ref{eq: 6j_braiding}}
    \begin{gathered}
    \tikzdiag[scale=2]{
    \draw[bstdhl, midarrow=0.5] (0.5,-1.1) -- (0.5,-0.6) node[black, pos=0, below]{\small $(x_{123},a_{123})$};
    \draw[bstdhl, midarrow=0.5] (0.5,-0.6) -- (0.125,-0.05) node[black, pos=0.5, left]{\small $(x_{13},a_{13})$};
    \draw[bstdhl, midarrow=0.5] (0.5,-0.6) .. controls (0.95,-0.3) and (1.25,0.1) .. (1.25,0.5) node[black, tikzdot, pos=0]{} node[black, pos=0.75, right]{\small $(x_2,a_2')$};
    \draw[bstdhl, midarrow=0.9] (1.25,0.5) .. controls (1.25,0.9) and (0.5,0.9) .. (0.5,1.3) -- (0.5,1.6) node[black, pos=1, above]{\small $(x_2,a_2)$};
    \fill[white] (0.875,0.9) circle (3.5pt);
    \draw[bstdhl, midarrow=0.5] (0.125,-0.05) .. controls (0.3,0.15) and (0.5,0.25) .. (0.5,0.5) node[black, pos=1, right]{\small $(x_3,a_3')$};
    \draw[bstdhl, midarrow=0.9] (0.5,0.5) .. controls (0.5,0.9) and (1.25,0.9) .. (1.25,1.3) -- (1.25,1.6) node[black, pos=1, above]{\small $(x_3,a_3)$};
    \draw[bstdhl, midarrow=0.5] (0.125,-0.05) -- (-0.25,1.6) node[black, tikzdot, pos=0]{} node[black, pos=1, above]{\small $(x_1,a_1)$};
    }
    = \sum_{J_{12}} \Big(\frac{x_2}{q}\Big)^{-J_{13}} \frac{\Lambda_{J_{13,2}}(x_{13},x_2)}{\Lambda_{J_{12}}(x_1,x_2)} \sj{x_3}{x_1}{x_{13}}{x_2}{x_{123}}{x_{12}} \tikzdiag[scale=2]{
    \draw[bstdhl, midarrow=0.5] (0.5,-1) -- (0.5,-0.5) node[black, pos=0, below]{\small $(x_{123},a_{123})$};
    \draw[bstdhl, midarrow=0.5] (0.5,-0.5) -- (1.25,0.6) node[black, pos=1, above]{\small $(x_3,a_3)$};
    \draw[bstdhl, midarrow=0.5] (0.5,-0.5) -- (0.125,0.05) node[black, tikzdot, pos=0]{} node[black, pos=0.5, left]{\small $(x_{12},a_{12})$};
    \draw[bstdhl, midarrow=0.5] (0.125,0.05) -- (0.5,0.6) node[black, pos=1, above]{\small $(x_2,a_2)$};
    \draw[bstdhl, midarrow=0.5] (0.125,0.05) -- (-0.25,0.6) node[black, tikzdot, pos=0]{} node[black, pos=1, above]{\small $(x_1,a_1)$};
    }
    \end{gathered}
\end{equation}

For a set of $I$ strands, let $\lambda_I$ to be the weight of the fused strands, $J_I=\sum_{i\in I}\lambda_i-\lambda_I$ is the total weight label and $x_I=q^{2\lambda_I+1}$ is its color. Given $J_{123} = N$, we have: 
\begin{equation} \label{eq: 6j_theta}
x_I = q^{1-|I|-2J_I} \prod_{i\in I} x_i, \qquad \theta_I = (-1)^{J_I}\, q^{J_I(J_I+|I|-1)} \prod_{i\in I} x_i^{-J_I}.
\end{equation}
The $6j$ should satisfy the following shadow world identities.\\
Orthogonality:
\begin{align} \label{eq: 6j_orthogonality}
    \sum_{J_{12}} \sj{x_1}{x_2}{x_{12}}{x_3}{x_{123}}{x_{23}} \sj{x_3}{x_2}{x'_{23}}{x_1}{x_{123}}{x_{12}} = \delta_{J_{23},J'_{23}}
\end{align}
where $x'_{23} = x_2x_3q^{-2J'_{23}-1}$. \\
The Racah identity:
\begin{align} \label{eq: 6j_racah}
    \sum_{J_{12}} \frac{1}{\theta_{12}} \sj{x_1}{x_2}{x_{12}}{x_3}{x_{123}}{x_{23}} \sj{x_3}{x_1}{x_{13}}{x_2}{x_{123}}{x_{12}} = \frac{\theta_{13}\,\theta_{23}}{\theta_{123}} \sj{x_1}{x_3}{x_{13}}{x_2}{x_{123}}{x_{23}}
\end{align}
The Biedenharn-Elliot identity: 
\begin{align} \label{eq: 6j_pentagon}
    \sum_{J_{23}} & \sj{x_1}{x_2}{x_{12}}{x_3}{x_{123}}{x_{23}} \sj{x_1}{x_{23}}{x_{123}}{x_4}{x_{1234}}{x_{234}} \sj{x_2}{x_3}{x_{23}}{x_4}{x_{234}}{x_{34}} \nonumber \\
    &= \sj{x_{12}}{x_3}{x_{123}}{x_4}{x_{1234}}{x_{34}} \sj{x_1}{x_2}{x_{12}}{x_{34}}{x_{1234}}{x_{234}}
\end{align}
And finally the Yang-Baxter identity: 
\begin{align} \label{eq: 6j_yang_baxter}
    \sum_{J_{12}} & \frac{1}{\theta_{12}\,\theta_{23}\,\theta_{24}} \sj{x_1}{x_2}{x_{12}}{x_3}{x_{123}}{x_{23}} \sj{x_4}{x_{12}}{x_{124}}{x_3}{x_{1234}}{x_{123}} \sj{x_4}{x_2}{x_{24}}{x_1}{x_{124}}{x_{12}} \nonumber \\
    &= \sum_{J_{234}} \frac{\theta_{1234}}{\theta_{234}\,\theta_{123}\,\theta_{124}} \sj{x_4}{x_{23}}{x_{234}}{x_1}{x_{1234}}{x_{123}} \sj{x_4}{x_2}{x_{24}}{x_3}{x_{234}}{x_{23}} \sj{x_1}{x_{24}}{x_{124}}{x_3}{x_{1234}}{x_{234}}
\end{align}

Relations \eqref{eq: 6j_braiding}, \eqref{eq: 6j_orthogonality}, \eqref{eq: 6j_yang_baxter}, \eqref{eq: 6j_racah}, \eqref{eq: 6j_pentagon} hold when all strands are colored by highest weight Verma modules as in \cite{solovyev2024infinite}. We have not checked the regimes \eqref{eq: mixed_tensors1} and \eqref{eq: mixed_tensors2}, but we expect many of these to hold as $q$-series identities or $q^{-1}$-series identities. It would be interesting to use the inversion of the 6j-symbols defined and studied here to perform an analogue of the inverted state sums of \cite{park2021inverted} in the shadow-world framework of \cite{solovyev2024infinite}.

\section{The \texorpdfstring{$F_K$}{F\_K} invariants of different knots}\label{sec: Montesinos}

$F_K(x,q)$ is computed by colouring the knot with the Verma module $M_\lambda$ of $U_q(\mathfrak{sl}_2)$. In the large colour $R$-matrix model, it is the reduced quantum trace of a braid which sums over the weight spaces of every strand. We work in the fusion basis instead by decomposing the tensor products and summing over the highest weights of the fused modules. We do this because the $R$-matrix is diagonal on the fused modules, so a twist region with any number of crossings needs only one sum. Therefore, every knot is built from the eigenvalues of the $R$-matrix, the quantum Clebsch-Gordan coefficients ($3j$ symbols) and their rotation coefficients, and the quantum Racah-Wigner coefficients ($6j$ symbols). 
We set a strand pointing up carries the highest weight module $M_\lambda$ with the colour $x$, and a strand pointing down carries its dual, the lowest weight module $M_\lambda^{*}$ with the colour $x^{-1}$. Thus, two neighbouring strands fusing into $J$ can only be parallel $(\pa)$ or antiparallel $(\ap)$.
\begin{align}
\pa:\quad & M_\lambda\otimes M_\lambda=\bigoplus_{J\ge0}M_{2\lambda-J} & x_{12}&=x^2q^{-2J-1} & J&\ge0\label{fk:par}\\
\ap:\quad & M_\lambda\otimes M_\lambda^{*}\ \text{ in the inverted regime and form } M_{-1-J} & x_{12}&=q^{-2J-1} & J&\le-1.
\end{align}
Importantly, the channel $J=-1$ of an $\ap$ pair is the trivial module which is a cap or a cup. Now, we know that the $R$-matrix commutes with $U_q(\mathfrak{sl}_2)$ and it is diagonal on the channels. The eigenvalue of the braid generator $\sigma$ multiplying the channel $J$ is
\begin{equation}
(-1)^J\,q^{J(J+1)}\,(x_1x_2)^{-J}
=(-1)^J\,q^{\,\lambda_{12}(\lambda_{12}+1)-\lambda_1(\lambda_1+1)-\lambda_2(\lambda_2+1)-2\lambda_1\lambda_2}
\qquad \lambda_{12}=\lambda_1+\lambda_2-J 
\end{equation}
and the opposite crossing $\sigma^{-1}$ multiplies it by the inverse, $(-1)^J\,q^{-J(J+1)}\,(x_1x_2)^{J}$. On a parallel pair with positive channels, $\sigma$ is the positive crossing, but on an antiparallel pair with mixed channel the sign changes, so $\sigma$ becomes the negative crossing. For a twist region with $n$-th power of one $R$-matrix, the eigenvalue is
\begin{align}
\text{on} \pa:\quad&\Bigl[(-1)^{J+1}\,q^{J(J+1)+1}\,x^{-2J-1}\Bigr]^{n} & J&\ge0\\
\text{on}\ap:\quad&\Bigl[(-1)^{J+1}\,q^{J(J+1)}\Bigr]^{n} & J&\le-1.
\end{align}

\subsection{Double twist knots}

$D(p,h)$ has the form $\sigma_2^{\,p}\,\sigma_1^{-h}$ and it's closed by a cap on the strands $(1,2)$, a cup on the strands $(2,3)$, and opened at the other two ends. We denote it to have $p$ half-twists on horizontal region $(2,3)$ and $h$ half-twists on vertical region $(1,2)$. We can observe that $D(p,h)$ is the two-bridge link of the fraction $h+1/p=(ph+1)/p$. Its double branched cover is the lens space $L(ph+1,p)$, so its
determinant is $|H_1(L(ph+1,p))|=|ph+1|$. Therefore, it becomes a double twist knot when its determinant is odd, because for a Seifert matrix $V$
\[
\det L=|\Delta_L(-1)|=\bigl|\det(V+V^{T})\bigr|\equiv\det(V-V^{T})\pmod 2
\]
and $V-V^{T}$ is the intersection form of the Seifert surface whose determinant is $1$ for one boundary component and $0$ for others. So $D(p,h)$ is a knot when $ph$ is even. In Park's notation, $K_{m,p}=D(2p,-2m)$ and $K_{m+\frac12,-p}=D(-2p,-2m-1)$.

\begin{figure}[!ht]
\centering
\begin{tikzpicture}[scale=0.78,thick]

\draw (0,5.0) arc (180:0:0.6);
\draw (2.4,6.0)--(2.4,4.4);
\draw (1.2,5.0)--(1.2,4.4);
\draw (0.9,3.4) rectangle (2.7,4.4); \node at (1.8,3.9) {$p$};
\draw (0,5.0)--(0,2.6);
\draw (1.2,3.4)--(1.2,2.6); \draw (2.4,3.4)--(2.4,0.8);
\draw (-0.3,1.6) rectangle (1.5,2.6); \node at (0.6,2.1) {$h$};
\draw (0,1.6)--(0,0); \draw (1.2,1.6)--(1.2,0.8);
\draw (1.2,0.8) arc (180:360:0.6);
\node[above] at (2.4,6.0) {\small open};
\node[below] at (0,0) {\small open};
\node[left] at (-0.05,3.6) {\small $1$}; \node[left] at (1.2,3.05) {\small $2$}; \node[right] at (2.4,2.4) {\small $3$};
\node at (1.2,-1.1) {(a)};

\begin{scope}[xshift=7.2cm]
\draw (0,5.0) arc (180:0:0.6);
\draw (2.4,6.0)--(2.4,5.0);
\draw (1.2,5.0)--(1.8,4.4); \draw (2.4,5.0)--(1.8,4.4);
\draw[line width=1.6pt] (1.8,4.4)--(1.8,3.6); \node[right] at (1.85,4.0) {\small $J_p$};
\draw (1.8,3.6)--(1.2,3.1); \draw (1.8,3.6)--(2.4,3.1);
\draw (2.4,3.1)--(2.4,0.8);
\draw (0,5.0)--(0,3.1);
\draw (0,3.1)--(0.6,2.6); \draw (1.2,3.1)--(0.6,2.6);
\draw[line width=1.6pt] (0.6,2.6)--(0.6,1.8); \node[left] at (0.55,2.2) {\small $J_h$};
\draw (0.6,1.8)--(0,1.3); \draw (0.6,1.8)--(1.2,1.3);
\draw (0,1.3)--(0,0); \draw (1.2,1.3)--(1.2,0.8);
\draw (1.2,0.8) arc (180:360:0.6);
\foreach \p in {(1.8,4.4),(1.8,3.6),(0.6,2.6),(0.6,1.8)} \fill \p circle (2pt);
\node[above] at (2.4,6.0) {\small open};
\node[below] at (0,0) {\small open};
\node at (1.2,-1.1) {(b)};
\end{scope}
\end{tikzpicture}
\caption{$D(p,h)$ with one opening.}
\end{figure}
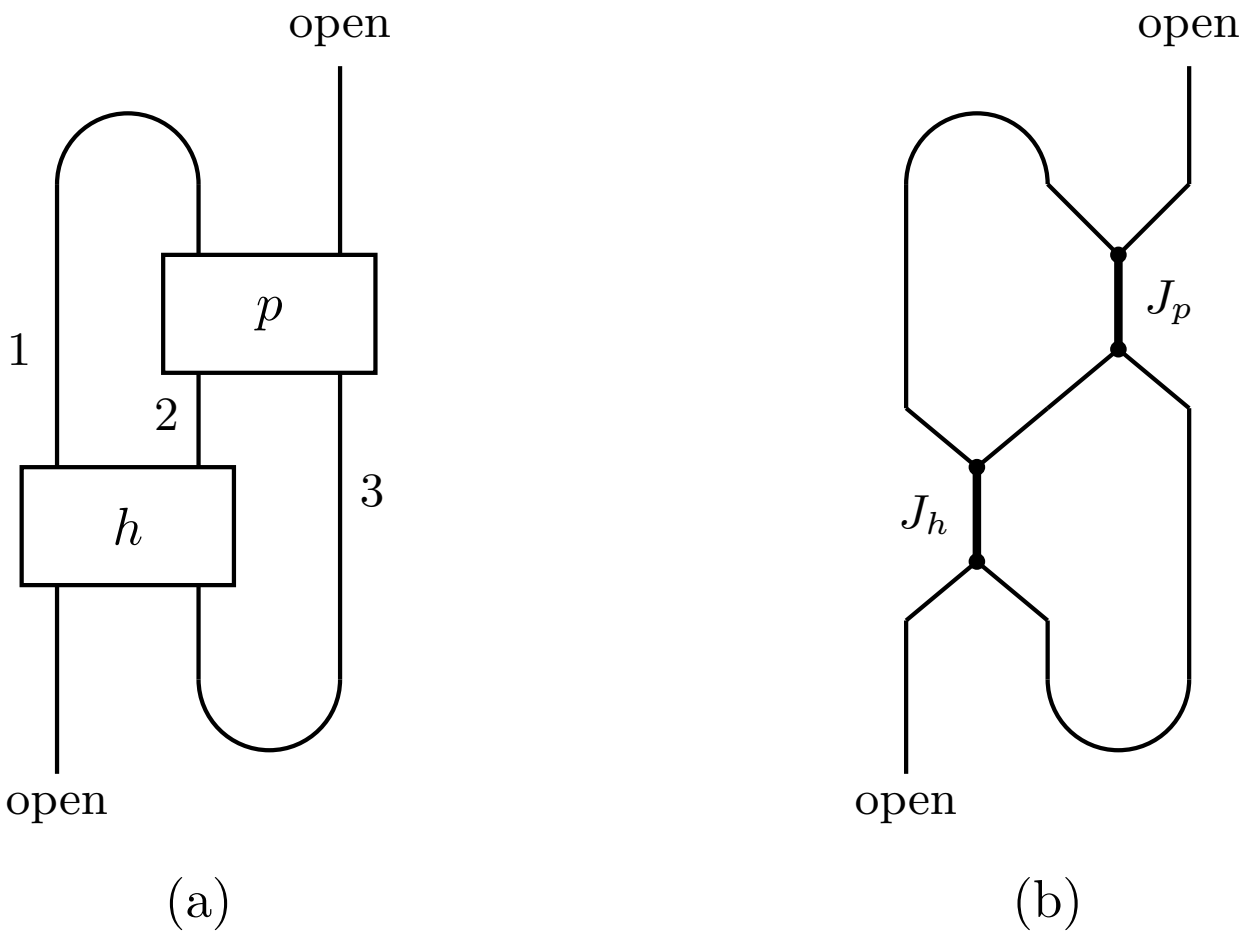
A double twist knot exists except for the case when both $p$ and $h$ are odd. Given that a cap makes the strands $1$, $2$ antiparallel and a cup makes the strands $2$, $3$ antiparallel, the rule is
\begin{itemize}
\item for $p$ even and $h$ odd, the colours of the strands are $(x^{-1},x,x)$; the vertical region is antiparallel with $J_h\le-1$ and the horizontal region is parallel with $J_p\ge0$.
\item for $p$ even and $h$ even, the colours of the strands are $(x,x^{-1},x)$; the vertical region is antiparallel with $J_h\le-1$ and the horizontal region is antiparallel with $J_p\le-1$.
\item for $p$ odd and $h$ even, the colours of the strands are $(x,x^{-1},x)$; the vertical region is parallel with $J_h\ge0$ and the horizontal region is antiparallel with $J_p\le-1$.
\end{itemize}
Using Lemma 6.2 in Solovyev, we can find the general expression of the double twist knots: \\
$p$ even, $h$ odd:
\begin{equation}
\begin{aligned}
    F_{D(p,h)}(x,q) = {} & -\frac{1}{x-x^{-1}} \sum_{J_h \leq -1}\, \sum_{J_p \geq 0}\;
    \Big[ (-1)^{J_p+1} q^{J_p(J_p+1)+1} x^{-2J_p-1} \Big]^{p}\, \Big[ (-1)^{J_h+1} q^{J_h(J_h+1)} \Big]^{-h} \\
    & \times \big( q^{2J_h+1} - q^{-2J_h-1} \big) \big( x^{2}q^{-2J_p-1} - x^{-2}q^{2J_p+1} \big)\;
    \sj{x}{q^{-2J_h-1}}{x}{x}{x^{2}q^{-2J_p-1}}{x}
\end{aligned}
\end{equation}
$p$ even, $h$ even:
\begin{equation}
\begin{aligned}
    F_{D(p,h)}(x,q) = {} & (x-x^{-1}) \sum_{J_p \leq -1}\, \sum_{J_h \leq -1}\;
    \Big[ (-1)^{J_p+1} q^{J_p(J_p+1)} \Big]^{p}\, \Big[ (-1)^{J_h+1} q^{J_h(J_h+1)} \Big]^{-h} \\
    & \times F_1(x,x^{-1},J_p)\; F_2(x^{-1},x,J_h)\;
    \sj{x}{x^{-1}}{q^{-2J_h-1}}{x}{x}{q^{-2J_p-1}}
\end{aligned}
\end{equation}
$p$ odd, $h$ even:
\begin{equation}
\begin{aligned}
    F_{D(p,h)}(x,q) = {} & -\frac{1}{x-x^{-1}} \sum_{J_p \leq -1}\, \sum_{J_h \geq 0}\;
    \Big[ (-1)^{J_p+1} q^{J_p(J_p+1)} \Big]^{p}\, \Big[ (-1)^{J_h+1} q^{J_h(J_h+1)+1} x^{-2J_h-1} \Big]^{-h} \\
    & \times \big( q^{2J_p+1} - q^{-2J_p-1} \big) \big( x^{2}q^{-2J_h-1} - x^{-2}q^{2J_h+1} \big)\;
    \sj{x}{q^{-2J_p-1}}{x}{x}{x^{2}q^{-2J_h-1}}{x}
\end{aligned}
\end{equation}
Here are a few examples of double twist knots, which agree with previous calculation in \cite{Park}. 
\begin{align*}
4_1=D(3,-2):\;\; &-x^{-1}-2x^{-3}-(q^{-2}+3+q^2)\,x^{-5}-(2q^{-4}+2q^{-2}+5+2q^2+2q^4)\,x^{-7}-\cdots\\[2pt]
m(5_2)=D(2,-4):\;\; &(-q^{-2}+1-q^4+q^{10}-q^{18}+\cdots)\,x\\
&+(-q^{-2}+1+q^2-q^4-q^6-q^8+q^{10}+q^{12}+q^{14}+q^{16}-\cdots)\,x^3+\cdots\\[2pt]
6_1=D(5,-2):\;\; &(-1+q^2-q^6+q^{12}-q^{20}+\cdots)\,x^{-1}\\
&+(-1+q^2-q^4-q^6+q^8+q^{10}+q^{12}-q^{14}-\cdots)\,x^{-3}+\cdots\\[2pt]
m(7_3)=D(3,4):\;\; &(-q^{-4}+q^{-2}-q^2+q^8-q^{16}+\cdots)\,x^{3}+\cdots
\end{align*}

\subsection{Rational Tangles and Montesinos Knots}

Let $[t_1,\dots,t_n]$ be nonzero integers with $n$ odd, drawn as Fig.~\ref{fig:column}: a cap on the pair $(1,2)$ at the top, then $t_1$ half-twists on $(2,3)$, $-t_2$ on $(1,2)$, $t_3$ on $(2,3)$, \dots, $t_n$ on $(2,3)$. The rational tangle $[t_1,\dots,t_n]$ is the $3$-braid in the form of
\begin{equation}
\sigma_2^{\,t_1}\,\sigma_1^{-t_2}\,\sigma_2^{\,t_3}\cdots\sigma_1^{\,-t_{n-1}}\,\sigma_2^{\,t_n}
\end{equation}
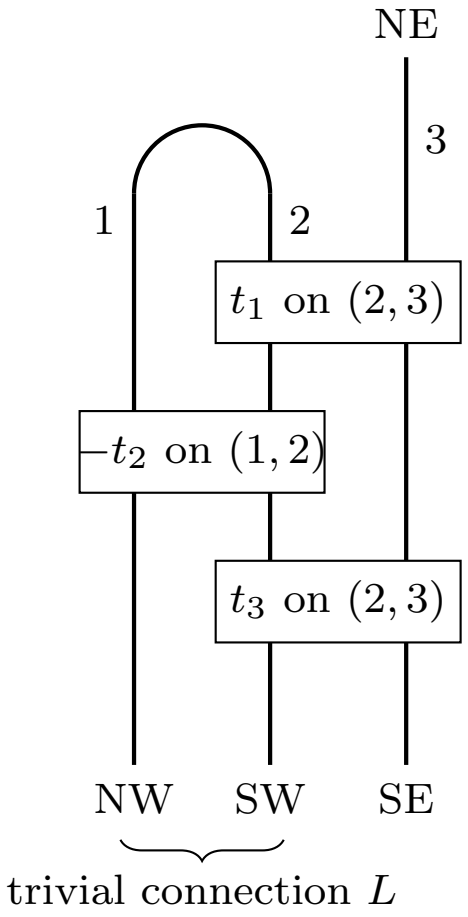
\begin{figure}[t]
\centering
\begin{tikzpicture}[scale=0.9,every node/.style={font=\footnotesize}]

\begin{scope}
 \draw[thick] (0,0) -- (0,4.2);           
 \draw[thick] (1,0) -- (1,4.2);           
 \draw[thick] (2,0) -- (2,5.2);           
 \draw[thick] (0,4.2) arc (180:0:0.5);
 \filldraw[fill=white,draw=black] (0.6,3.1) rectangle (2.4,3.7); \node at (1.5,3.4) {$t_1$ on $(2,3)$};
 \filldraw[fill=white,draw=black] (-0.4,2.0) rectangle (1.4,2.6); \node at (0.5,2.3) {$-t_2$ on $(1,2)$};
 \filldraw[fill=white,draw=black] (0.6,0.9) rectangle (2.4,1.5); \node at (1.5,1.2) {$t_3$ on $(2,3)$};
 \node[below] at (0,0) {NW}; \node[below] at (1,0) {SW}; \node[below] at (2,0) {SE}; \node[above] at (2,5.2) {NE};
 \node[left] at (0,4.0) {1}; \node[right] at (1,4.0) {2}; \node[right] at (2,4.6) {3};
 \draw[decorate,decoration={brace,mirror,amplitude=4pt}] (-0.1,-0.55) -- (1.1,-0.55) node[midway,below=3pt] {trivial connection $L$};
\end{scope}
\end{tikzpicture}
\caption{The rational tangle $[t_1,t_2,t_3]$.}
\label{fig:column}
\end{figure}
The tangle can be classified by its fraction
\begin{equation}
\frac{\beta}{\alpha}=\cfrac{1}{t_n+\cfrac{1}{t_{n-1}+\cdots+\cfrac{1}{t_1}}}\,.
\end{equation}
On the other hand, the Montesinos knot $M(e;\beta_1/\alpha_1,\dots,\beta_m/\alpha_m)$ has $m$ rational tangles and $e$ half-twists. It is a knot when $\alpha_1\cdots\alpha_m\,(e+\sum_i\beta_i/\alpha_i)$ is odd because this is its determinant. The double branched cover of a Montesinos link is the Seifert fibered space over $S^2$ with the exceptional fibres $(\alpha_i,\beta_i)$. Its $H_1$ is generated by $c_1,\dots,c_m$ and the fibre $f$ with $\alpha_ic_i+\beta_if=0$ and $c_1+\dots+c_m=e\,f$. The determinant is therefore
\[
\det M=\left|\det\begin{pmatrix}\alpha_1&&&\beta_1\\&\ddots&&\vdots\\&&\alpha_m&\beta_m\\1&\cdots&1&-e\end{pmatrix}\right|
=\Bigl|\,\alpha_1\cdots\alpha_m\Bigl(e+\sum_{i=1}^{m}\frac{\beta_i}{\alpha_i}\Bigr)\Bigr| .
\]

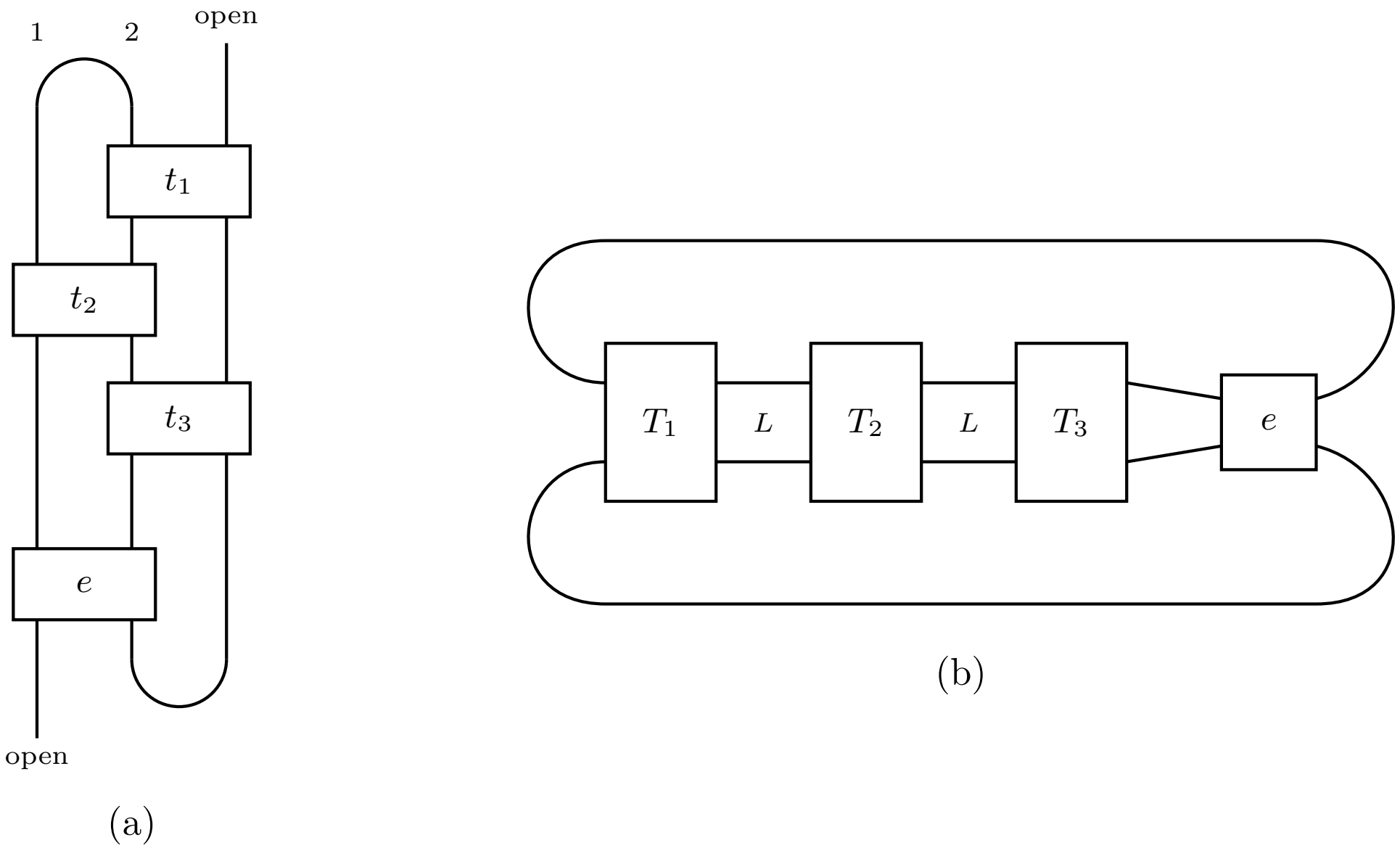
\begin{figure}[!ht]
\centering
\begin{tikzpicture}[scale=0.72,thick]
\draw (0,8.2) arc (180:0:0.6);
\draw (2.4,9.0)--(2.4,7.7); \draw (1.2,8.2)--(1.2,7.7);
\draw (0.9,6.8) rectangle (2.7,7.7); \node at (1.8,7.25) {\small $t_1$};
\draw (0,8.2)--(0,6.2); \draw (1.2,6.8)--(1.2,6.2); \draw (2.4,6.8)--(2.4,4.7);
\draw (-0.3,5.3) rectangle (1.5,6.2); \node at (0.6,5.75) {\small $t_2$};
\draw (0,5.3)--(0,3.2); \draw (1.2,5.3)--(1.2,4.7);
\draw (0.9,3.8) rectangle (2.7,4.7); \node at (1.8,4.25) {\small $t_3$};
\draw (1.2,3.8)--(1.2,3.2); \draw (2.4,3.8)--(2.4,1.2);
\draw (0,3.2)--(0,2.6); \draw (1.2,3.2)--(1.2,2.6);
\draw (-0.3,1.7) rectangle (1.5,2.6); \node at (0.6,2.15) {\small $e$};
\draw (0,1.7)--(0,0.2); \draw (1.2,1.7)--(1.2,1.2);
\draw (1.2,1.2) arc (180:360:0.6);
\node[above] at (2.4,9.0) {\scriptsize open}; \node[below] at (0,0.2) {\scriptsize open};
\node[above] at (0,8.85) {\scriptsize $1$}; \node[above] at (1.2,8.85) {\scriptsize $2$};
\node at (1.2,-0.9) {(a)};
\begin{scope}[xshift=7.2cm,yshift=3.2cm]
\foreach \i/\lab in {0/{T_1},2.6/{T_2},5.2/{T_3}} {
  \draw (\i,0) rectangle (\i+1.4,2); \node at (\i+0.7,1) {\small $\lab$};
}
\draw (7.8,0.4) rectangle (9.0,1.6); \node at (8.4,1) {\small $e$};
\foreach \a/\b in {1.4/2.6,4.0/5.2} { \draw (\a,1.5)--(\b,1.5); \draw (\a,0.5)--(\b,0.5); \node at (\a+0.6,1.0) {\scriptsize $L$}; }
\draw (6.6,1.5)--(7.8,1.3); \draw (6.6,0.5)--(7.8,0.7);
\draw (9.0,1.3) .. controls (10.2,1.6) and (10.4,3.3) .. (9.0,3.3) -- (0,3.3) .. controls (-1.4,3.3) and (-1.2,1.5) .. (0,1.5);
\draw (9.0,0.7) .. controls (10.2,0.4) and (10.4,-1.3) .. (9.0,-1.3) -- (0,-1.3) .. controls (-1.4,-1.3) and (-1.2,0.5) .. (0,0.5);
\node at (4.5,-2.2) {(b)};
\end{scope}
\end{tikzpicture}
\caption{(a) the rational knot $R(e;\beta/\alpha)$ (b) The Montesinos knot $M(e;T_1,T_2,T_3)$}
\end{figure}

A rational tangle can be seen as multiple double twist knots connecting together. Therefore, at any given height, there can be three types of colours:
\begin{equation}
\begin{array}{c@{\qquad\qquad}c@{\qquad\qquad}c}
(x^{-1},x,x) & (x,x^{-1},x) & (x,x,x^{-1})\\[3pt]
(1,2)\ \ap\quad(2,3)\ \pa & (1,2)\ \ap\quad(2,3)\ \ap & (1,2)\ \pa\quad(2,3)\ \ap
\end{array}
\end{equation}

From the possible colour combinations, we can see that it's impossible for two consecutive regions both going parallel. Also, going down from the cap, we know that: $1.$ below the cap the colours are $(x^{-1},x,x)$ or $(x,x^{-1},x)$. $2.$ a region with an odd number of crossings on an $\ap$ pair exchanges the two colours of this pair, and every other region leaves the colours unchanged.

In the end, the $e$ region is $e$ half-twists which pairs $(1,2)$ below the tangles. The cup on $(2,3)$ needs the strands $2$ and $3$ to be antiparallel below the $e$ region, so the colours there must be $(x,x,x^{-1})$ or $(x,x^{-1},x)$. Thus, for one tangle, if it ends with $(x^{-1},x,x)$ $e$ must be odd, if $(x,x^{-1},x)$ $e$ must be even, and if $(x,x,x^{-1})$ $e$ can be any integer. For $m$ tangles which end with the same colours, the first condition becomes $e+m$ even and the other two do not change. 

In the language of physics, one can understand a strand pointing up is a particle with colour $x$, a strand pointing down is its antiparticle. Parallel means two particles with channels depend on $x$, while antiparallel means a particle–antiparticle pair. Caps and cups give $-1$ which is the vacuum. In addition, parity must be preserved here in order to close the braid, so there can be only even exchanges for strands with different modules. So a $(x,x)$ allows any $e$, and a $(x,x^{-1})$ needs an even number of exchanges, which means $e$ even if the tangles end with $(x,x^{-1},x)$ and $e+m$ even if they end with $(x^{-1},x,x)$. 

Seeing strands as particles, two spin-$\tfrac12$ particles have $2\times2=4$ states and these split into the total spin $1$ and $0$,
\begin{equation}
V_{1/2}\otimes V_{1/2}=V_1\oplus V_0 .
\end{equation}
The total spin can be viewed as fused here: in it the two particles behave as one particle of spin $1$ or $0$. The exchange of the two particles commutes with the total spin, so by Schur's lemma it is a number on each spin, $+1$ on $V_1$ and $-1$ on $V_0$, and $e$ exchanges are $(+1)^e$ and $(-1)^e$. Similarly, for our strands with Verma modules, we can view the channel $L$ as the number of the total spins, which carries the fused module at the end and all twist numbers. Therefore, the $e$ region is this number to the power $-e$ and every tangle is also a number on the $L$.

Since every piece of the knot commutes with $U_q(\mathfrak{sl}_2)$ and acts on the channel $L$ as a scalar, each tangle is a sum over the channels $J_1,\dots,J_n$ of its regions, and the closure is the quantum dimension of the channel. Let $J_k\ge0$ if the region $k$ is $\pa$ and $J_k\le-1$ if it is $\ap$, and let the channel of $e$ be $J_{n+1}=L$. Then
\begin{equation}\label{eq: montesinos}
    F_{M(e;\,\beta_1/\alpha_1,\dots,\beta_m/\alpha_m)}(x,q)=\sum_{L}\,N(L)\,\prod_{i=1}^{m}T_{\beta_i/\alpha_i}(L).
\end{equation}
$N(L)$ is the $e$ region together with the closure. It depends on the colours below the tangles:
\begin{equation}\label{eq: montesinos_N}
N(L)=\left\{\begin{array}{ll}
(x,x,x^{-1}),\ L\ge0: & \Bigl[(-1)^{L+1}q^{L(L+1)+1}x^{-2L-1}\Bigr]^{-e}\,\bigl(x^{-2}q^{2L+1}-x^{2}q^{-2L-1}\bigr)\\[10pt]
(x^{-1},x,x),\ L\le-1: & \Bigl[(-1)^{L+1}q^{L(L+1)}\Bigr]^{-e}\,\bigl(q^{2L+1}-q^{-2L-1}\bigr)\\[10pt]
(x,x^{-1},x),\ L\le-1: & \Bigl[(-1)^{L+1}q^{L(L+1)}\Bigr]^{-e}\,\bigl(q^{2L+1}-q^{-2L-1}\bigr)\,\Bigl[F_1(x,x^{-1},L)\Bigr]^{-m}
\end{array}\right.
\end{equation}
$T_{\beta/\alpha}(L)$ is the rational tangle $[t_1,\dots,t_n]$ of the fraction $\beta/\alpha$. Its region $n+1$ is the $e$ region, which is $\parallel$ in the first case of \eqref{eq: montesinos_N} and $\nparallel$ in the other two:
\begin{equation}\label{eq: montesinos_T}
\begin{aligned}
&T_{\beta/\alpha}(L)=\sum_{J_1,\dots,J_n}\ \prod_{k=1}^{n}\\[4pt]
&\quad\left\{\begin{array}{ll}
k\text{ is }\parallel: & \Bigl[(-1)^{J_k+1}q^{J_k(J_k+1)+1}x^{-2J_k-1}\Bigr]^{(-1)^{k+1}t_k}\ \dfrac{x^{-2}q^{2J_k+1}-x^{2}q^{-2J_k-1}}{x-x^{-1}}\\[16pt]
k\text{ is }\nparallel: & \Bigl[(-1)^{J_k+1}q^{J_k(J_k+1)}\Bigr]^{(-1)^{k+1}t_k}\
   \underbrace{F_1(x,x^{-1},J_k)}_{\substack{\text{only if the region }k-1\text{ is }\parallel\\ \text{or is the cap }(k=1)}}\ \
   \underbrace{F_2(x^{-1},x,J_k)}_{\text{only if the region }k+1\text{ is }\parallel}
\end{array}\right.\\[6pt]
&\quad\times\left\{\begin{array}{ll}
k\text{ is }\nparallel,\ k+1\text{ is }\parallel: & \sj{x}{q^{-2J_k-1}}{x}{x}{x^{2}q^{-2J_{k+1}-1}}{x}\\[14pt]
k\text{ is }\parallel,\ k+1\text{ is }\nparallel: & \sj{x}{q^{-2J_{k+1}-1}}{x}{x}{x^{2}q^{-2J_k-1}}{x}\\[14pt]
k\text{ and }k+1\text{ are }\nparallel: & \sj{x}{x^{-1}}{q^{-2J_{k+1}-1}}{x}{x}{q^{-2J_k-1}}
\end{array}\right.
\end{aligned}
\end{equation}

In the $(x,x^{-1},x)$ case of $L$, the last region of every tangle and the $e$ region are both $\ap$ so the vertex between them is not rotated. The sum therefore becomes $F_1(x,x^{-1},L)$ times the tangle. Here are some non-fibered Montesinos knots which are all expanded at $x$ at $\infty$, with $q$-series expansion:\\
\begin{align*}
m(10_{50})&=M(-5;\tfrac{11}{7},\tfrac{5}{3},\tfrac{1}{2}):\;\;(-q^{-4}+q^{-2}-q^2+q^8-q^{16}+\cdots)\,x^{-5}\\
&\quad+(-3q^{-4}+3q^{-2}+1-3q^2-q^4-q^6+3q^8+q^{10}+q^{12}+q^{14}-\cdots)\,x^{-7}\\
&\quad+(2q^{-6}-8q^{-4}+5q^{-2}+6-5q^2-4q^4-6q^6+5q^8+\cdots)\,x^{-9}+\cdots\\[2pt]
10_{51}&=M(-5;\tfrac{11}{7},\tfrac{1}{3},\tfrac{3}{2}):\;\;(q^{-2}-1+q^4-q^{10}+q^{18}-\cdots)\,x^{-5}\\
&\quad+(3q^{-2}-3-q^2+3q^4+q^6+q^8-3q^{10}-q^{12}-q^{14}-q^{16}+\cdots)\,x^{-7}\\
&\quad+(-2q^{-4}+8q^{-2}-7-4q^2+5q^4+2q^6+6q^8-\cdots)\,x^{-9}+\cdots\\[2pt]
m(10_{56})&=M(-5;\tfrac{9}{7},\tfrac{5}{3},\tfrac{1}{2}):\;\;(-q^{-4}+q^{-2}-q^2+q^8-q^{16}+\cdots)\,x^{-5}\\
&\quad+(-4q^{-4}+4q^{-2}+2-4q^2-2q^4-2q^6+4q^8+2q^{10}+2q^{12}+2q^{14}-\cdots)\,x^{-7}\\
&\quad+(q^{-6}-11q^{-4}+10q^{-2}+10-8q^2-10q^4-12q^6+7q^8+\cdots)\,x^{-9}+\cdots\\[2pt]
10_{57}&=M(-5;\tfrac{9}{7},\tfrac{1}{3},\tfrac{3}{2}):\;\;(q^{-2}-1+q^4-q^{10}+q^{18}-\cdots)\,x^{-5}\\
&\quad+(4q^{-2}-4-2q^2+4q^4+2q^6+2q^8-4q^{10}-2q^{12}-2q^{14}-2q^{16}+\cdots)\,x^{-7}\\
&\quad+(-q^{-4}+11q^{-2}-12-8q^2+8q^4+8q^6+12q^8-\cdots)\,x^{-9}+\cdots\\[2pt]
10_{65}&=M(-5;\tfrac{5}{4},\tfrac{5}{3},\tfrac{1}{3}):\;\;(q^{-2}-1+q^4-q^{10}+q^{18}-\cdots)\,x^{-5}\\
&\quad+(3q^{-2}-3-q^2+3q^4+q^6+q^8-3q^{10}-q^{12}-q^{14}-q^{16}+\cdots)\,x^{-7}\\
&\quad+(-q^{-4}+7q^{-2}-8-3q^2+6q^4+3q^6+5q^8-\cdots)\,x^{-9}+\cdots\\[2pt]
m(10_{72})&=M(-7;\tfrac{7}{5},\tfrac{5}{3},\tfrac{3}{2}):\;\;(-q^{-4}+q^{-2}-q^2+q^8-q^{16}+\cdots)\,x^{-5}\\
&\quad+(-5q^{-4}+5q^{-2}+3-5q^2-3q^4-3q^6+5q^8+3q^{10}+3q^{12}+3q^{14}-\cdots)\,x^{-7}\\
&\quad+(-15q^{-4}+14q^{-2}+16-9q^2-16q^4-21q^6+6q^8+\cdots)\,x^{-9}+\cdots\\[2pt]
m(10_{76})&=M(-7;\tfrac{5}{3},\tfrac{5}{3},\tfrac{1}{2}):\;\;(-q^{-4}+q^{-2}-q^2+q^8-q^{16}+\cdots)\,x^{-5}\\
&\quad+(-3q^{-4}+3q^{-2}+1-3q^2-q^4-q^6+3q^8+q^{10}+q^{12}+q^{14}-\cdots)\,x^{-7}\\
&\quad+(2q^{-6}-8q^{-4}+6q^{-2}+5-6q^2-3q^4-5q^6+6q^8+\cdots)\,x^{-9}+\cdots\\[2pt]
10_{77}&=M(-7;\tfrac{5}{3},\tfrac{1}{3},\tfrac{3}{2}):\;\;(q^{-2}-1+q^4-q^{10}+q^{18}-\cdots)\,x^{-5}\\
&\quad+(3q^{-2}-3-q^2+3q^4+q^6+q^8-3q^{10}-q^{12}-q^{14}-q^{16}+\cdots)\,x^{-7}\\
&\quad+(-q^{-4}+7q^{-2}-8-3q^2+6q^4+3q^6+5q^8-\cdots)\,x^{-9}+\cdots\\[2pt]
m(10_{128})&=M(-2;\tfrac{4}{7},\tfrac{2}{3},\tfrac{1}{2}):\;\;(q^{-6}-q^{-4}+1-q^6+q^{14}-\cdots)\,x^{-5}\\
&\quad+(q^{-6}-q^{-4}-q^{-2}+1+q^2+q^4-q^6-q^8-q^{10}-q^{12}+\cdots)\,x^{-7}\\
&\quad+(q^{-6}-q^{-4}-q^{-2}+q^2+2q^4-2q^{10}-2q^{12}-q^{14}+\cdots)\,x^{-9}+\cdots\\[2pt]
m(10_{134})&=M(-2;\tfrac{2}{7},\tfrac{2}{3},\tfrac{1}{2}):\;\;(q^{-6}-q^{-4}+1-q^6+q^{14}-\cdots)\,x^{-5}\\
&\quad+(2q^{-6}-2q^{-4}-2q^{-2}+2+2q^2+2q^4-2q^6-2q^8-2q^{10}-2q^{12}+\cdots)\,x^{-7}\\
&\quad+(-q^{-8}+4q^{-6}-2q^{-4}-5q^{-2}-1+3q^2+8q^4+2q^6-\cdots)\,x^{-9}+\cdots
\end{align*}

\section{Towards Higher Genus Hilbert Spaces} \label{sec: higher_genus}
\begin{figure}[h]
\centering
\includegraphics[width=0.5\textwidth]{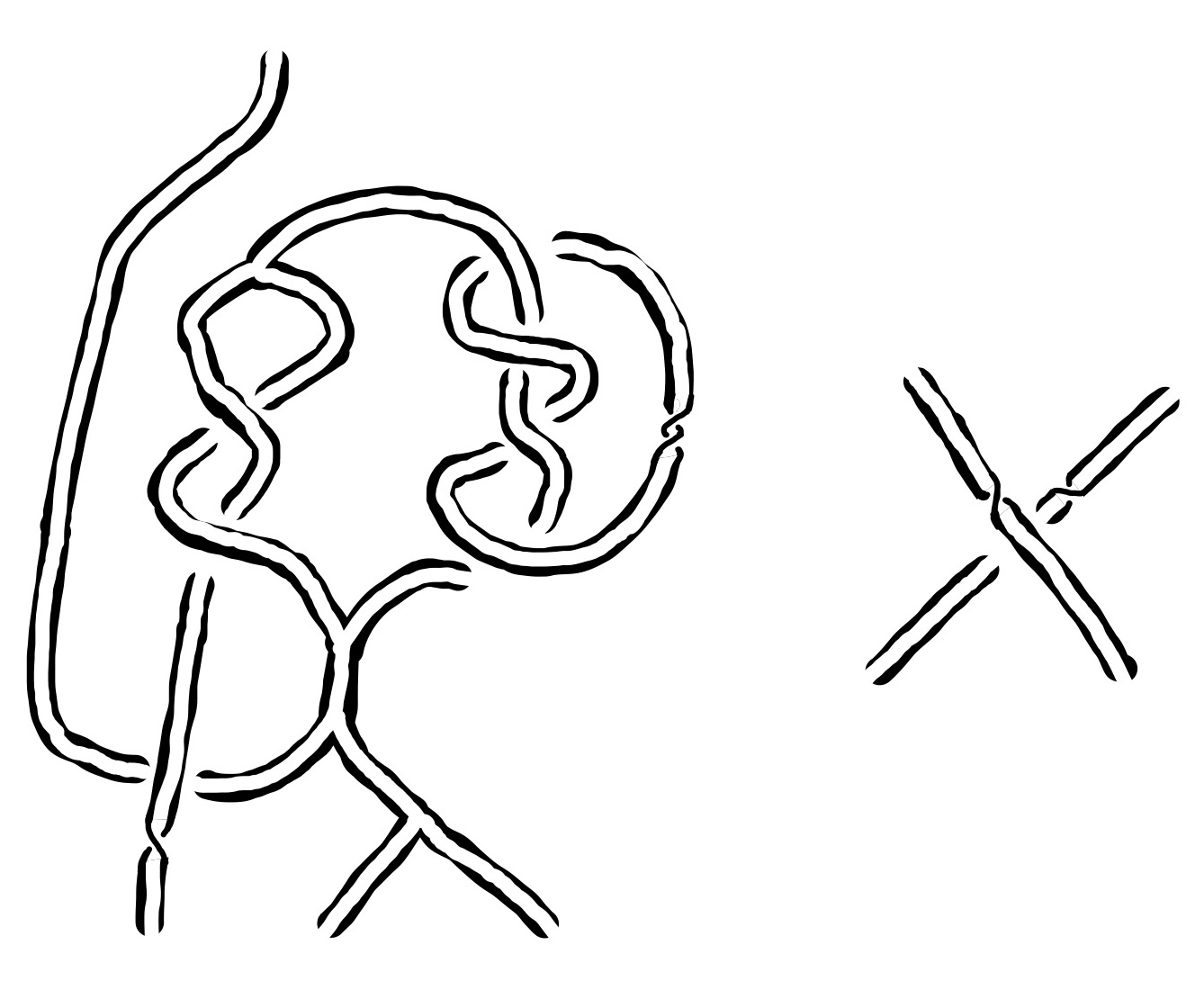}
\caption{Two examples of ribbon graphs. On the left, we have a ribbon $(3,1)$-graph and on the right, we have a ribbon $(2,2)$-graph. Note that on the right, we have written the inverted R-matrices in ribbon form, since they flip the highest and lowest Vermas. }
\label{Ribbon_graph_examples}
\end{figure}

The main topological application we have in mind for Quantum Clebsch-Gordon coefficients and 6j-symbols is the development of a theory of ribbon graph invariants, and the graphical calculus thereof, for analytically continued Verma module representations of $\mathcal{U}_q(\mathfrak{sl}_2)$, and consequently, the study of higher genus Hilbert spaces of the $\hat{Z}$-TQFT. For finite-dimensional representations of quantum groups, a comprehensive theory of ribbon graphs was achieved in \cite{reshetikhin1990ribbon}. It would be interesting to see what kind of functional can be defined in a similar spirit. 
\begin{defn}
    A \textbf{ribbon $(k,l)$-graph} is a surface in $\R^2 \times [0,1]$ that meets $k$ points in $\R^2 \times \{0\}$ and $l$ points in $\R^2 \times \{1\}$. We allow for knotted annuli and trivalent vertices in the bulk. See Fig. \ref{Ribbon_graph_examples} for examples. We can make these into \textbf{directed ribbon graphs} by assigning a direction to each strand. And finally we can assign a color (Verma module of generic weight $+$ a sign) to each strand and annulus, making them into \textbf{colored directed ribbon graphs} (CDRs). 
\end{defn}

Applying the state-sum to a connected CDR $(k,l)$-graph, should (partially) give us a wavefunction in $$\mathcal{H}(\Sigma_{g,k+l})$$ with $g$ being the genus of the graph and $k+l$ being the number of punctures. We will focus on CDR $(0,0)$-graphs for the time being. Additionally, we take the Hilbert space of the genus $g$ surface to be of the form, 
$$\mathcal{H}(\Sigma_g) = comp\bigg(\C_q (X_1,X_2,...,X_g, Y_1, Y_2, ..., Y_g) /\thicksim  \bigg) $$
Where for $comp()$, we take to mean the completion ala \cite{GJ} and for $\thicksim$ we take to be the $q$-commutation relation on intersecting cycles. That is, $X_i$ and $Y_i$ represent holonomies for the $\pi_1$-generating simple closed curves of $\Sigma_g$, $\alpha_i$ and $\beta_i$. A Heegaard decomposition of a closed, connected, oriented 3-manifold $M$ specifies the data, 
$$M \cong H'_g \cup_\phi H_g$$

\begin{figure}[h]
\centering
\includegraphics[width=0.5\textwidth]{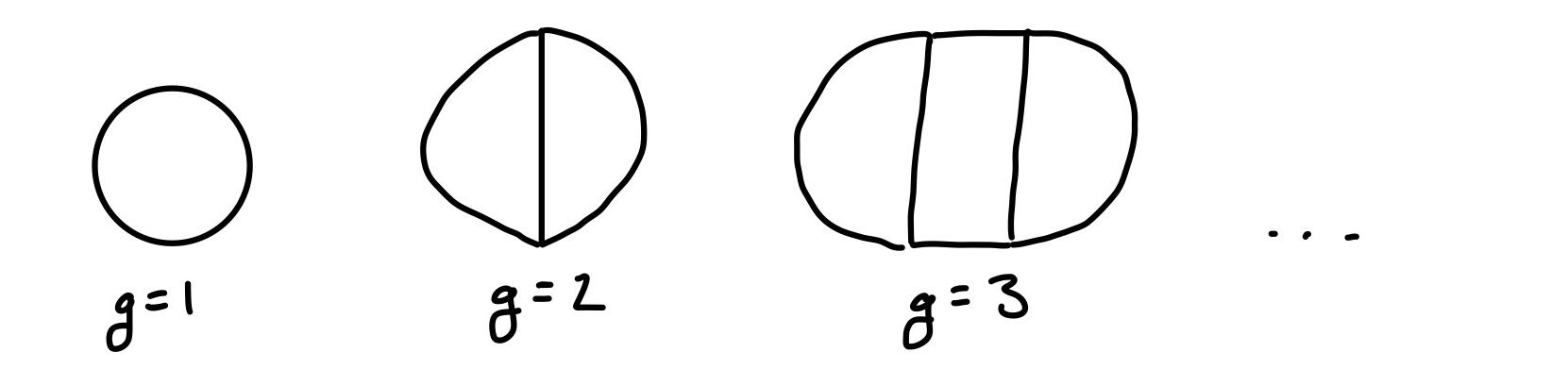}
\caption{The first few handlebodies constructed using 3j-symbols.}
\label{handlebodies}
\end{figure}

Where $\phi$ is an element of the mapping class group of $\Sigma_g$, $MCG(\Sigma_g)$ and $H_g$ denotes the genus $g$ handlebody (see Fig. \ref{handlebodies} for their planar diagrams). Since the Hilbert spaces come with representations of the corresponding mapping class groups,
$$MCG(\Sigma_{g,n}) \longrightarrow GL(\mathcal{H}(\Sigma_{g,n}))$$

we can calculate the amplitude of $M$ by computing the innerproduct, 
$$\langle M \rangle = \bra{H_g}\phi \ket{H_g}$$

Unfortunately (or maybe fortunately...), computing the mapping class group action explicitly on higher genus Hilbert spaces is not easy and it is a current direction of research. Regardless, for the purposes of computing amplitudes, we can surpass this hurdle using the following trick. 
\subsection{Describing the Mapping Class Group Action}
\begin{figure}[h]
\centering
\includegraphics[width=0.8\textwidth]{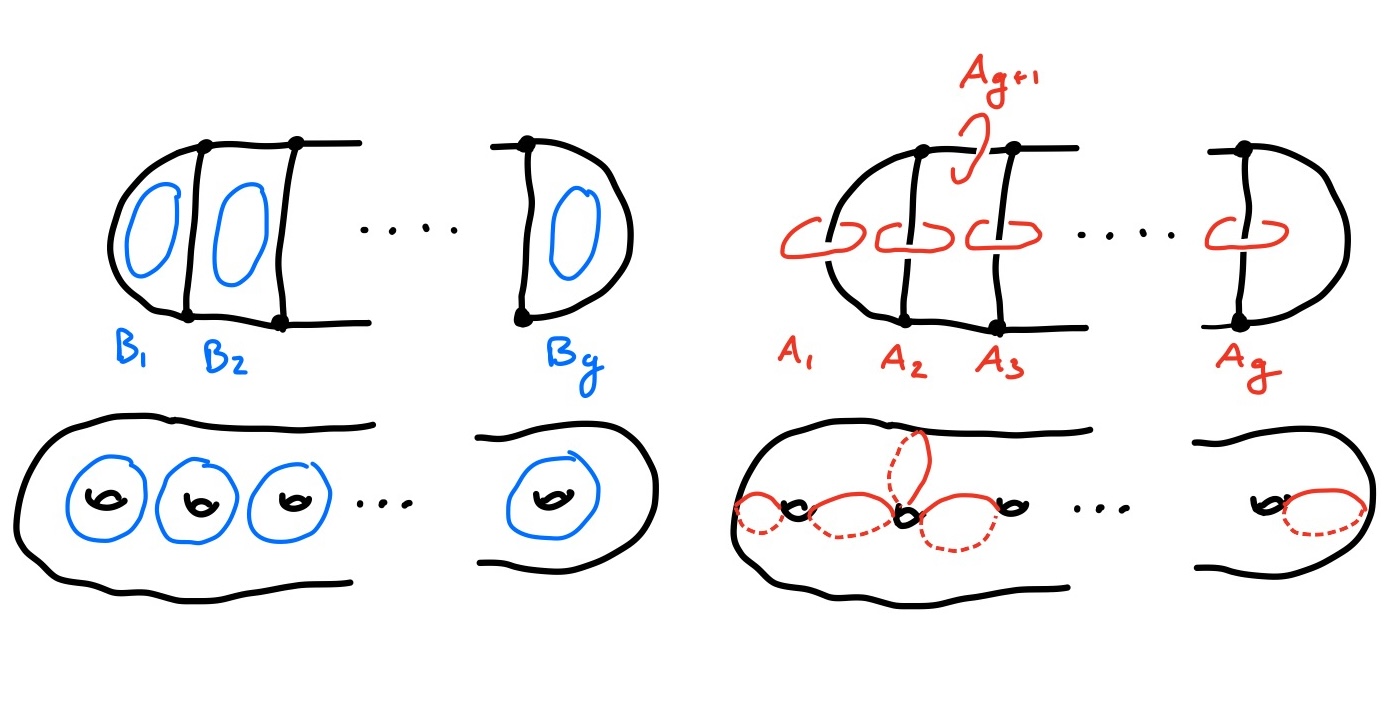}
\caption{The simple closed curves on $\Sigma_g$, whose Dehn twists generate $MCG(\Sigma_g)$. We write them in ribbon graph form (as actions on the genus $g$ handle body) and as cycles in some genus $g$ surface in a small neighborhood away from the handlebody complement }
\label{cycles_genus_g_surface}
\end{figure}

Let us first describe the mapping class group of a genus $g$ Riemann Surface. $MCG(\Sigma_g)$ is generated by the elements corresponding to Dehn twists around the generating curves of the genus $g$ surface (See Fig. \ref{cycles_genus_g_surface}).
$$MCG(\Sigma) = \langle A_1,A_2,...,A_{g+1},B_1,B_2,...,B_g|\thicksim\rangle  $$
Above, $\thicksim$, is the set of relations obeyed by the generators. We do not write them here, though they are well known and become obvious after representing their action with Kirby diagrams. 

Now, we explicitly show how to represent an action of $\phi \in MCG(\Sigma_g)$ as Dehn surgery on a ribbon graph. For simplicity, we assume $\phi$ is acting on $H_g$, but this can be easily generalized to $\phi$ acting on any 3-manifold $M$ with $\partial M = \Sigma_g$. 

\begin{figure}[h]
\centering
\includegraphics[width=0.5\textwidth]{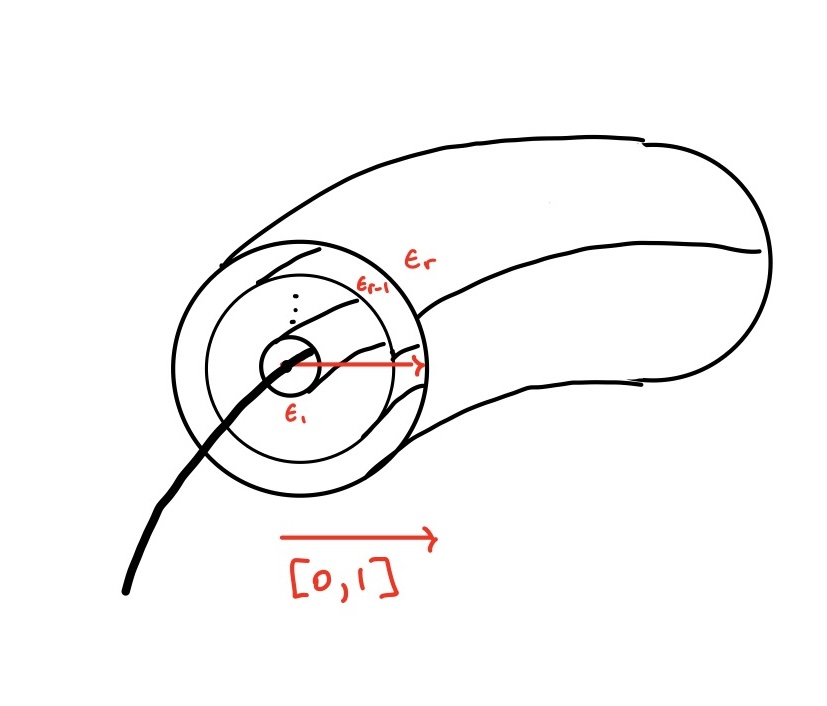}
\caption{The procedure of drawing $\Sigma_g$ surfaces based on composition order of the mapping classes. }
\label{epsilon_shells}
\end{figure}

\begin{itemize}
    \item Any such $\phi$ may be described as a composition of Dehn twists along simple closed curves of $\Sigma_g$. If the simple closed curve is $\lambda_i$, denote the corresponding Dehn twist as $\Lambda_i$ . Then, for some $r$. we write $$\phi = \Lambda_1 \Lambda_{2} ...\Lambda_{r-1} \Lambda_r $$
    \item Let $0<\epsilon_1<\epsilon_2<...<\epsilon_r<1$ and consider a neighborhood of $\Sigma_g$, $\Sigma_g\times [0,1]$. To construct the link surgery describing $M$, embed the simple closed curve $\lambda_i$ in $\Sigma_g \times \{\epsilon_i\}$ (See Fig. \ref{epsilon_shells}). Let this be the $i$th link component, $L_i$. Depending on the orientation of $\lambda_i$, we assign $L_i$ either $+1$ or $-1$ framing. In the end, we get a link $L = \{(\lambda_i, \epsilon_i)\}^r_{i=1}$, made up of unknots, all with surgery coefficients $\pm1$, entangled appropiately with the ribbon graph corresponding to $H_g$. 
\end{itemize}

The question of how to exactly do these surgeries in the $\hat{Z}$-TQFT framework quickly arises and one way to do this consistently is to embed the outputs of statesums in the Hilbert spaces $\mathcal{H}(\Sigma_g)$. Firstly, one notices that all state sums of ribbon graphs have a nice form that can be exploited. Let $\Gamma$ be a ribbon $(0,0)$-CDR, then the functional always outputs an expression of the form,
$$\langle \Gamma \rangle = q^{(\lambda,Q\lambda) } F_{\Gamma} (\{X_i\};q)$$ 
With $Q$ some integer matrix. Ordinarily, when $\Gamma$ is a link, then $Q$ is the linking matrix with diagonal the framings of individual components. For ribbon graphs, `linking' matrix may be inappropiate terminology, but it is nevertheless crucial for embedding $\langle \Gamma \rangle $ into the Hilbert space, as this mapping is explicitly given by, 

$$q^{(\lambda,Q\lambda) } F_{\Gamma} (\{X_i\};q) \longmapsto \sum_{\mathbf{n}}\mathbf{Y^n} \mathbf{X}^{Q_0 \mathbf{n}} F_{\Gamma} (\{X_i\};q) \in \mathcal{H}(\partial M_\Gamma)$$

Then, at this point, doing Dehn surgery on the annuli of $\Gamma$ reduces to the cases considered in \cite{GJ}. 

\begin{figure}[h]
\centering
\includegraphics[width=0.8\textwidth]{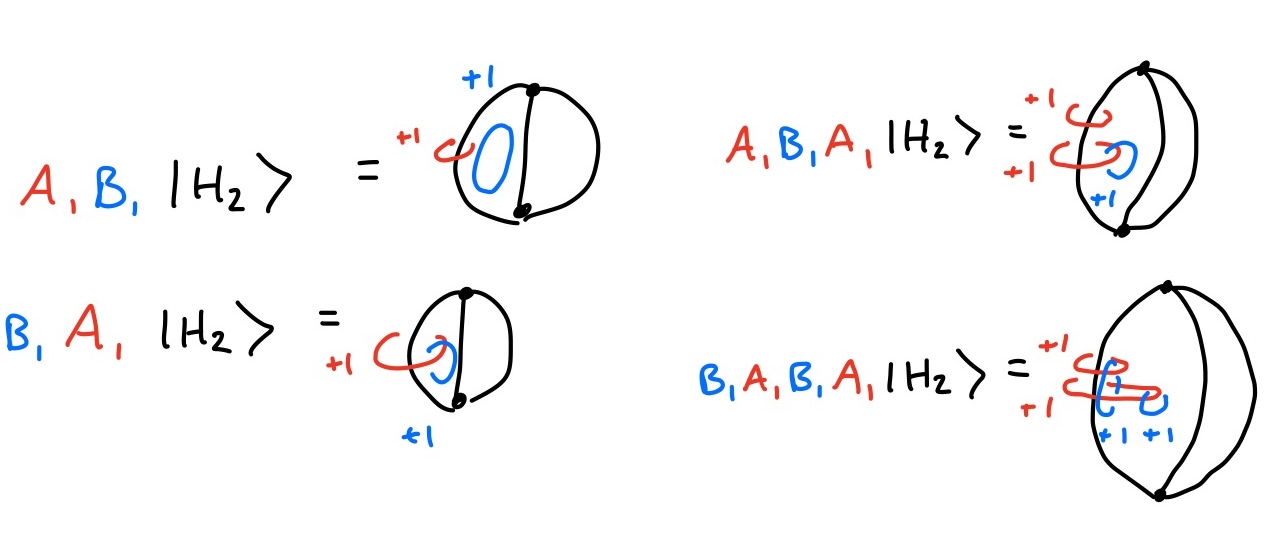}
\caption{Some simple examples of the mapping class group action being converted to surgeries on ribbon graphs.}
\label{mcg_action_examples}
\end{figure}

\subsection{An Example}

Consider the 3-manifold $M_p$ resulting with Heegaard splitting described by $M_p= H_2 \cup_{\phi_p} H_2$, with, 
$$\phi_p = A_1 A_2 B_2^{-1} B_1^2 A_2 B_1^p A_1$$
This corresponds to $-p-6$ surgery on $3_1$, 
$$M_p = S^3_{-p-6}(3_1)$$
Using the rules above, we can convert this mapping class into the following ribbon $(0,0)$-graph with surgery coefficients. 
\begin{figure}[h]
\centering
\includegraphics[width=0.7\textwidth]{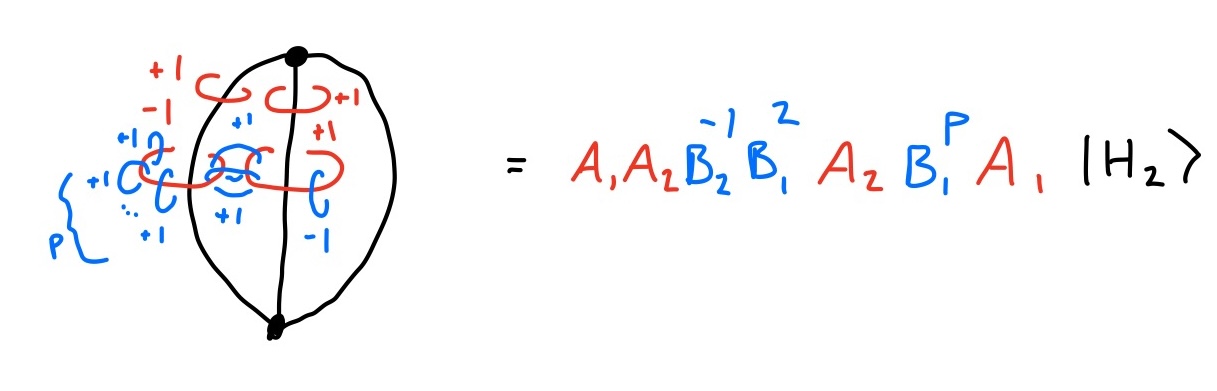}

\label{surgery_on_3_1}
\end{figure}

\begin{figure}[h]
\centering
\includegraphics[width=0.5\textwidth]{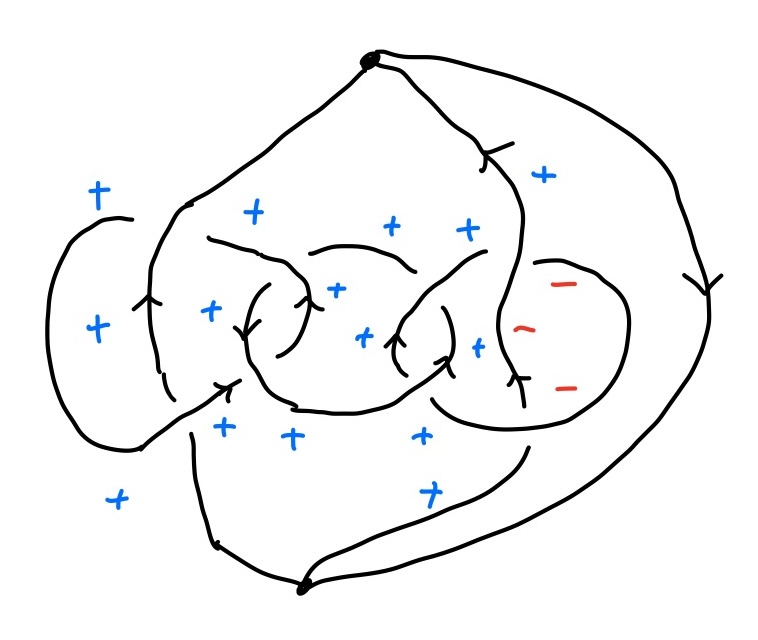}
\caption{Sign diagram for the state-sum calculation of the mapping class action on $H_2$.}
\label{diagram_for_3_1_surgeries}
\end{figure}

Now, we could compute this graph straight from the state-sum if we wanted, but it is much easier to reduce this diagram and pass redundant unknots to surgery coefficients by doing Kirby moves. In the end, we are left with the much simpler graph in Fig. \ref{diagram_for_3_1_surgeries}. Now, the unknots have surgery coefficients $(-p-1, \frac{1}{2}, 2)$. Doing the state-sum associated to this diagram gives us, 

$$q^{(\lambda,Q\lambda)}\sum_{\mathbf{a}} (R_{x_3, x_1})^{a_3,a_4}_{a_1,a_2} (R^\dashv_{x_3, x_4})^{a_6,a_7}_{a_4,a_5} (R^\vdash_{x_4, x_5})^{a_8,a_9}_{a_6,a_7} (R_{x_1, x_2})^{a_1,a_{11}}_{a_3,a_6} (R_{x_4, x_5})^{a_{13},a_{12}}_{a_5,a_{12}}(R_{x_5, x_4})^{a_{9},a_{15}}_{a_{13},a_{14}} (R^{-1}_{x_2, x_5})^{a_{12},a_{17}}_{a_{10},a_{16}} (R^{-1}_{x_5, x_2})^{a_{18},a_{16}}_{a_{15},a_{17}}$$
$$\times\begin{bmatrix}
    x_1 &x_2&J\\
    a_2&a_{10}&*
\end{bmatrix}^{\tilde \pi} \begin{bmatrix}
    x_1 &x_2&J\\
    a_{11}&a_{18}&*
\end{bmatrix}^{\tilde \psi} \times \prod_{i} \big( \curvearrowright_i \big)$$

Now, we embed $\langle \Gamma\rangle$ into the Hilbert space using the procedure decribed above, 
$$\langle \Gamma\rangle \mapsto \ket{\Gamma} \in \mathcal{H}(\Sigma_2) \otimes\mathcal{H}(T^2)^{\otimes 3}$$

And we may finally compute $\phi \cdot \ket{H_2}$ via, 
$$\phi_p \cdot \ket{H_2} = A_1 A_2 \bigg( \bra{\mathbb{S}_{-p-1}}\otimes \bra{\mathbb{S}_{\frac{1}{2}}} \otimes \bra{\mathbb{S}_{2}} \cdot \ket{\Gamma}\bigg) $$

To take the inner product with $\bra{H_2}$, we again take the constant term (or contour integral) of $x_1, x_2$ and we sum over $J$ on both sides. The result is given by, 
$$\bra{H_2} \phi \ket{H_2} \cong  \frac{1}{(q-q^{-1})^2} \cdot \hat{Z}(S^3_{-p-6} (3_1);q)$$

Where, again, we take $\cong$ to be equal up to an overall factor of $\pm q^c$. In general, it is case that for a genus $g$ Heegaard splitting, the normalization factor is given by, 
$$\frac{1}{(q-q^{-1})^{2g-2}}$$

\section{Discussion} \label{sec: Discussion}
In this final section, we list several interesting future directions. 
\begin{itemize}
    \item \textbf{Higher genus Hilbert spaces:} Continuing along the direction of Section \ref{sec: higher_genus}, it would be interesting to precisely state what $\mathcal{H}(\Sigma)$ is and how the mapping class group would act on it. In principle, we gave a recipe to compute the MCG action explicitly on certain wavefunctions, but reverse-engineering the action on an arbitrary vector in the Hilbert space is a very promising and interesting direction. One can fill the genus $g$ handle-bodies with Wilson lines to compute more general actions and this ought to lead to similar conclusions. 
    \item \textbf{Hilbert spaces on punctured surfaces:} The quantum 3j symbols developed in this work provide a natural starting point for the study of punctured surfaces. It would be very interesting to use them to construct Hilbert spaces for $\Sigma_{g,n}$ such that we may recover $F_L$ for fibered links by tracing over $\mathcal{H}(\Sigma_{g,n})$. This is still an open problem. For $\Sigma_{1,1}$, for instance, the Hilbert space ought to admit a $\mathbb{Z}$ grading, which is clearly captured by the fusion indices $J$ in our formulation. Furthermore, what kind of gluing rules the modules $\mathcal{H}(\Sigma_{g,n})$ admit is also a very interesting direction. It is natural to conjecture $\mathcal{H}(\Sigma_2) \cong \bigoplus_J \mathcal{H}(\Sigma_{1,1})_J \otimes \mathcal{H}(\Sigma_{1,1})_J $, for instance, but one would need to make precise sense of this. 
    \item \textbf{GPPV invariants for ribbon graphs:} In \cite{reshetikhin1990ribbon}, a general theory of ribbon graph invariants was developed using trivalent vertices as well as braiding matrices. It would be interesting to see what classes of ribbon graphs the constructions in this paper could be rigorously defined for and whether their convergence have a natural explanation.  
    \item \textbf{Categorification of 3j symbols:} In \cite{Gui}, the R-matrices of Verma modules were categorified into functors between KLRW-like categories. It would be interesting to categorify the quantum 3j symbols in this setting and study the categorified properties of the resulting functors. 
    \item \textbf{Triangulation of 3-manifolds: } 3-manifolds may be decomposed into ideal tetrahedra. It would be interesting to see if $\hat{Z}$ invariants for closed three manifolds could be defined using the inverted 6j symbols in this paper together with such a decomposition and whether such a description would widen the set of manifolds for which $\hat{Z}$ is defined. 
    \item \textbf{3j symbols from BPS counts:} The generalized $\hat{Z}$ invariants associated to 3-manifolds are expected to be skein-valued curve counts in open topological string theory (see \cite{chauhan2026open}, for instance). Recently in \cite{park2026flow}, computational techniques were developed for this in the case of 2 parallel M5-branes (whenever the 3-manifold is fibered). There, the braiding structure could be directly extracted from directly counting BPS bound states of M2-branes. It would be very interesting to see if similar techniques could be used to recover the trivalent vertices/ quantum 3j symbols. This could give insights into the deeper physical structure of the CFT whose conformal blocks were studied in this paper, perhaps even leading to an M-theory definition.
\end{itemize}

\subsection*{Acknowledgments}
We would like to thank Sergei Gukov and Mrunmay Jagadale for insightful discussions regarding this project. We also especially thank Sunghyuk Park for sharing an early draft on trivalent vertices and Dmitry Solovyev for numerous interesting conversations. P. Guicardi is thankful for the support of the Simons Foundation during the development of this project. M. Ji acknowledges support from Columbia CCE summer funding program and Caltech VURP program. 

\subsection*{AI Declaration}
We used Claude Opus 5.5 and Fable 5.2 to generate figures, write Mathematica code, translate knot conventions, and revise the formatting of the manuscript. All content in the paper was written and checked manually by the authors. The authors take full responsibility for the contents in the paper. 

\section*{Appendix}\label{sec: appendix}
\subsubsection*{Angular Momentum and Casimir Operator}

Recall that $3j$ symbols are components of the total angular momentum operator $\hat{J}^{2}\,|J,M\rangle=J(J+1)\,|J,M\rangle$. In the same way, for a fixed $a_1+a_2$, they are eigenvectors of the Casimir operator:
\begin{equation*}
\hat{C}\,\psi_J=c\,\psi_J .
\end{equation*}
Since
\begin{equation*}
|J,a\rangle=\sum_{a_1+a_2=J+a}\tilde{\psi}^{J}_{a_1,a_2}\,|a_1,a_2\rangle ,
\end{equation*}
we have
\begin{equation}
\sum_{a_1,a_2}\tilde{\psi}^{J}_{a_1,a_2}\,\hat{C}\,|a_1,a_2\rangle
=c\sum_{a_1,a_2}\tilde{\psi}^{J}_{a_1,a_2}\,|a_1,a_2\rangle .
\end{equation}
Recall the operators on a tensor product:
\begin{equation*}
\Delta(E)=E\otimes K+1\otimes E,\qquad
\Delta(F)=F\otimes1+K^{-1}\otimes F,\qquad
\Delta(K)=K\otimes K .
\end{equation*}
The Casimir operator is given by
\begin{equation}
\hat{C}=(q-q^{-1})^{2}\,FE+q\,K+q^{-1}K^{-1}
\end{equation}

This gives information about the Casimir operator. Label the state by $n=a_1$, $|n\rangle:=|a_1,a_2\rangle$, $\hat{C}$ sends $|n\rangle$ to $|n-1\rangle$ (through $E\otimes F$), to $|n\rangle$ (diagonal part), and to $|n+1\rangle$ (through $F\otimes E$):
\begin{equation*}
\Delta(\hat{C})\,|n,a_2\rangle
=D\,|n,a_2\rangle+U\,|n+1,a_2-1\rangle+L\,|n-1,a_2+1\rangle
\end{equation*}
Under the total weight $a_1+a_2=-1$ (the other $a_1+a_2$ have the same structure and the same limits), let $t=q^{2n}$ and $y=q^{2n+2}$. Then
\begin{equation}\label{eq: D_n}
D_n=q\,t\Bigl(x_1x_2+\frac{2x_2}{x_1}+\frac{1}{x_1x_2}\Bigr)-\frac{x_2}{x_1}\,q\,(1+q^{2})\,t^{2},
\end{equation}
and
\begin{equation*}
U_n=\frac{x_1}{y}\Bigl(1-\frac{y}{x_1^{2}}\Bigr)(1-y),
\qquad
L_{n+1}=\frac{y}{x_1}\,(1-y)\,\bigl(1-x_2^{2}\,y\bigr).
\end{equation*}
These give every column of the infinite-dimensional Casimir matrix
\begin{equation*}
C=\begin{pmatrix}
D_0 & L_1 & 0 & \cdots\\
U_0 & D_1 & L_2 & \cdots\\
0 & U_1 & D_2 & \cdots\\
\vdots & \vdots & \vdots & \ddots
\end{pmatrix}.
\end{equation*}
We can do a matrix transformation that makes it symmetric and leaves its eigenvalues unchanged, $C_{\mathrm{symmetric}}=S^{-1}CS$:
\begin{equation} \label{eq: Casimir_matrix}
C_{\mathrm{symmetric}}=\begin{pmatrix}
D_0 & T_0 & 0 & \cdots\\
T_0 & D_1 & T_1 & \cdots\\
0 & T_1 & D_2 & \cdots\\
\vdots & \vdots & \vdots & \ddots
\end{pmatrix},
\qquad
T_n=\sqrt{U_n\,L_{n+1}}=\sqrt{(1-y)^{2}\Bigl(1-\frac{y}{x_1^{2}}\Bigr)\bigl(1-x_2^{2}\,y\bigr)} .
\end{equation}
The Casimir matrix $C$ itself is independent of $J$, and in the symmetric form the eigenvector equation is $T_{n-1}\,\psi_{n-1}+D_n\,\psi_n+T_n\,\psi_{n+1}=c\,\psi_n$.

On the highest-weight vector $v$ of a module of colour $x=q^{2\lambda+1}$, $E\,v=0$ and $K\,v=q^{2\lambda}v$, so $\hat{C}\,v=(x+x^{-1})\,v$. The same value holds on every state, also in the lowest-weight modules. On the fused module it is
\begin{equation*}
c_J=x_{12}+x_{12}^{-1},\qquad x_{12}=x_1x_2\,q^{-2J-1}.
\end{equation*}
\subsection*{6j Derivation}
Write $x_i=q^{2\lambda_i+1}$ for $i=1,2,3$ and set
\[
A=\lambda_1+\lambda_2-\lambda_{12}\qquad B=\lambda_2+\lambda_3-\lambda_{23}\qquad N=\lambda_1+\lambda_2+\lambda_3-\lambda_{123}
\]
so that
\[
C=\lambda_{12}+\lambda_3-\lambda_{123}=N-A\qquad D=\lambda_1+\lambda_{23}-\lambda_{123}=N-B.
\]
$A$ is the fusion label of the strands $(1,2)$, $B$ of the strands $(2,3)$ and $N$ is for the total label. The colours are therefore
\begin{equation}
x_{12}=x_1x_2\,q^{-2A-1}\qquad x_{23}=x_2x_3\,q^{-2B-1}\qquad x_{123}=x_1x_2x_3\,q^{-2N-2}.
\end{equation}

With the notations, $6j$ symbol in \cite{solovyev2024infinite} is, 
\begin{align}
\sj{\lambda_1}{\lambda_2}{\lambda_{12}}{\lambda_3}{\lambda_{123}}{\lambda_{23}}_q &=\frac{\Delta(\lambda_1,\lambda_{23},\lambda_{123})}{\prod\limits_{j=0}^{D-1}[2\lambda_{23}-j]}\; \frac{\Delta(\lambda_2,\lambda_3,\lambda_{23})}{\prod\limits_{j=0}^{B-1}[2\lambda_3-j]}\;\frac{\Delta(\lambda_{12},\lambda_3,\lambda_{123})}{\prod\limits_{j=0}^{C-1}[2\lambda_{12}-j]}\; \frac{\Delta(\lambda_1,\lambda_2,\lambda_{12})}{\prod\limits_{j=0}^{A-1}[2\lambda_1-j]}\;\frac{1}{\prod\limits_{j=0}^{A-1}[2\lambda_2-j]}\notag\\[4pt] &\quad\times\sum_{z=0}^{A}\;\frac{(-1)^z}{[z]!\;[A-z]!\;[B-z]!\;[C-B+z]!}\; \prod_{j=0}^{N-z-1}[2\lambda_{123}+2+j]\notag\\[2pt] &\qquad\qquad\times\prod_{j=0}^{z-1}[2\lambda_1-D-j]\,[2\lambda_3-C-j]\;\prod_{j=0}^{A-z-1}[2\lambda_2-B-j]\,.
\end{align}
In order to invert it, we must first rewrite it in $q$-Pochhammers. Our vertices are related to those of Solovyev by
\begin{align}
    \tpsi &= \Delta(\lambda_1,\lambda_2,\lambda_{12})\,\psi, \qquad
    \tpi = \frac{\pi}{\Delta(\lambda_1,\lambda_2,\lambda_{12})}, \nonumber \\
    \Delta(\lambda_1,\lambda_2,\lambda_{12})^2 &= [J]!\,\prod_{j=0}^{J-1}\frac{[2\lambda_1-j]\,[2\lambda_2-j]}{[2\lambda_{12}+2+j]} = [J]!\;\widetilde{\Delta}^2(x_1,x_2,J),
\end{align}
with $J=\lambda_1+\lambda_2-\lambda_{12}$. Substituting them into Lemma 6.2,
\begin{equation}
\sum_{a_2,a_3,a_{12}}
\tj{\lambda_2}{\lambda_3}{\lambda_{23}}{a_2}{a_3}{a_{23}}^{\pi}
\tj{\lambda_{12}}{\lambda_3}{\lambda_{123}}{a_{12}}{a_3}{a_{123}}^{\psi}
\tj{\lambda_1}{\lambda_2}{\lambda_{12}}{a_1}{a_2}{a_{12}}^{\psi}
=
\sj{\lambda_1}{\lambda_2}{\lambda_{12}}{\lambda_3}{\lambda_{123}}{\lambda_{23}}
\tj{\lambda_1}{\lambda_{23}}{\lambda_{123}}{a_1}{a_{23}}{a_{123}}^{\psi}.
\end{equation}
We will get the renormalization factor of our $6j$ symbol
\begin{equation}
\sj{x_1}{x_2}{x_{12}}{x_3}{x_{123}}{x_{23}}\;:=\frac{\Delta(\lambda_1,\lambda_2,\lambda_{12})\,\Delta(\lambda_{12},\lambda_3,\lambda_{123})}{\Delta(\lambda_2,\lambda_3,\lambda_{23})\,\Delta(\lambda_1,\lambda_{23},\lambda_{123})};\sj{\lambda_1}{\lambda_2}{\lambda_{12}}{\lambda_3}{\lambda_{123}}{\lambda_{23}}_q\,.
\end{equation}
We need the following identities to express the inverted quantum $6j$ symbols
\begin{align}
[r]!&=(-1)^r\,q^{-r(r+1)/2}\;\frac{(q^2;q^2)_r}{(q-q^{-1})^r}\,\\
\prod_{j=0}^{r-1}[2\lambda-j]&=x^{r}\,q^{-r(r+1)/2}\;\frac{(x^{-2}q^2;q^2)_r}{(q-q^{-1})^r}\,\\
\prod_{j=0}^{r-1}[2\lambda+2+j]&=(-1)^r\,x^{-r}\,q^{-r(r+1)/2}\;\frac{(x^{2}q^2;q^2)_r}{(q-q^{-1})^r}\,.
\end{align}
For convenience, we can also shift the colours and group six factorials into two $q$-binomials
\[
\begin{array}{llll}
\lambda_{123}+\lambda_1-\lambda_{23} = 2\lambda_1-D
  &\Longrightarrow& x = x_1q^{-D}\\[2pt]
\lambda_{123}-\lambda_{12}+\lambda_3 = 2\lambda_3-C
  &\Longrightarrow& x = x_3q^{-C}\\[2pt]
\lambda_{2}+\lambda_{23}-\lambda_{3} = 2\lambda_2-B
  &\Longrightarrow& x = x_2q^{-B}
\end{array}
\]
\begin{equation}
\frac{[A]!\;[C]!}{[z]!\,[A-z]!\,[B-z]!\,[C-B+z]!}=q^{-z(A-z)-(B-z)(C-B+z)}\;\qbinom{A}{z}_q\qbinom{C}{B-z}_q.
\end{equation}

With these conventions, the $6j$ symbol of our vertices in $q$-Pochhammers is
\begin{equation}
\begin{aligned}
&\sj{x_1}{x_2}{x_{12}}{x_3}{x_{123}}{x_{23}}
=(-1)^N\,x_2^{A+B-3N}\;\frac{(x_3^{-2}q^2;q^2)_{C}}
{(x_1^{-2}x_2^{-2}q^{2A+2};q^2)_{A}\;(x_{12}^{-2}x_3^{-2}q^{2C+2};q^2)_{C}}\\[6pt]
&\quad\times\frac{1}{(x_3^{-2}q^2;q^2)_{B}\;(x_{23}^{-2}q^2;q^2)_{D}}\;
\sum_{z}\;\qbinom{A}{z}_q\qbinom{C}{B-z}_q\;(x_1x_3)^{2z-2N}\\[6pt]
&\quad\times q^{\,3N^2+4N-A-B-2(N+1)z}\;(x_{123}^{2}q^2;q^2)_{N-z}\;(x_2^{-2}q^{2B+2};q^2)_{A-z}\\[6pt]
&\quad\times(x_1^{-2}q^{2D+2};q^2)_{z}\;(x_3^{-2}q^{2C+2};q^2)_{z}
\end{aligned}\;
\end{equation}
\subsection*{Another Heegaard Splitting}

\begin{figure}[H]
\centering
\includegraphics[width=0.5\textwidth]{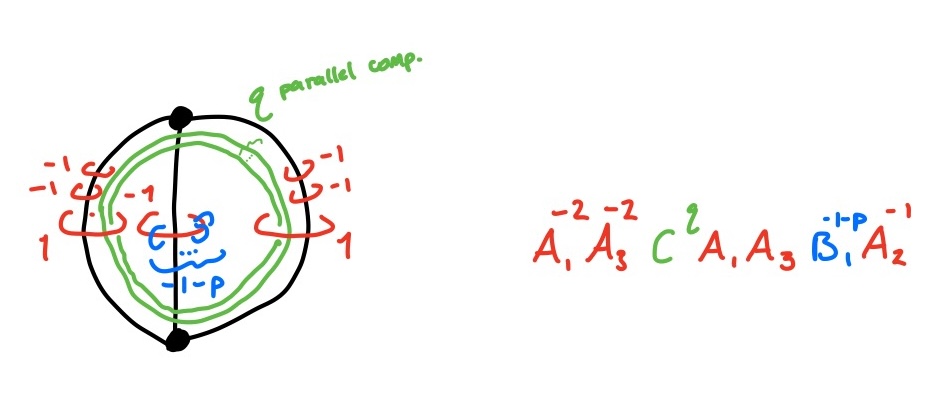}
\caption{Mapping class acting on $H_2$ which gives $(\frac{1}{q}-4, p-2)$-surgery on the Whitehead link}
\label{surgery_on_4_1}
\end{figure}

\begin{figure}[H]
\centering
\includegraphics[width=0.8\textwidth]{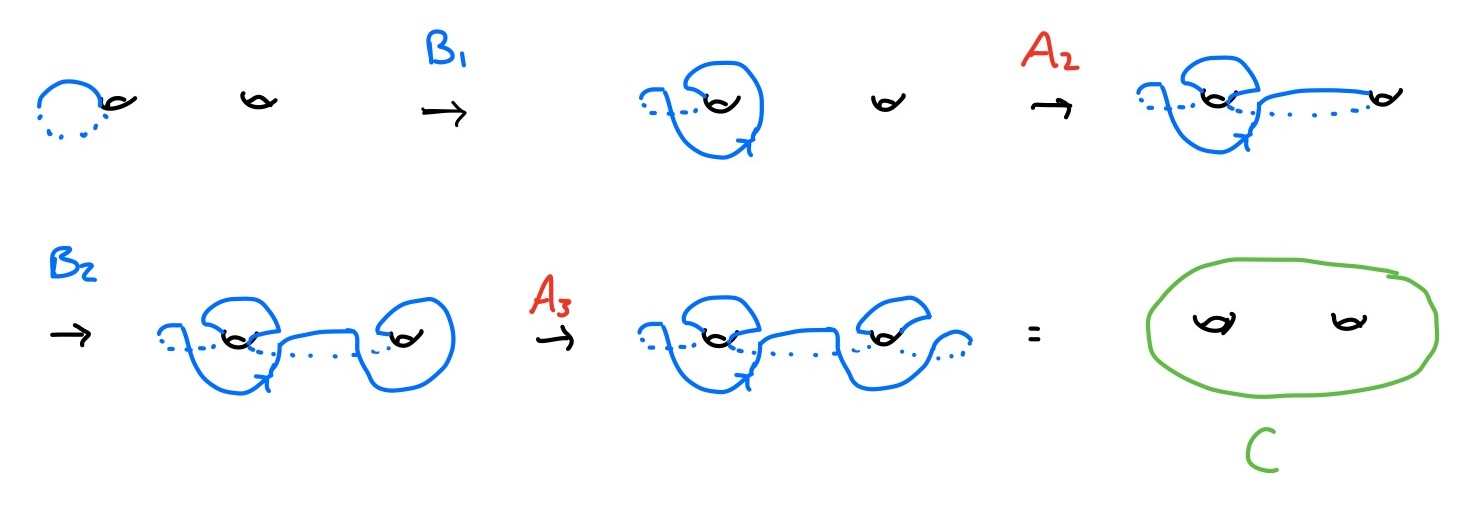}
\caption{Making the $C$ curve out of Lickorish generators.}
\label{C_curve}
\end{figure}

\begin{figure}[H]
\centering
\includegraphics[width=0.3\textwidth]{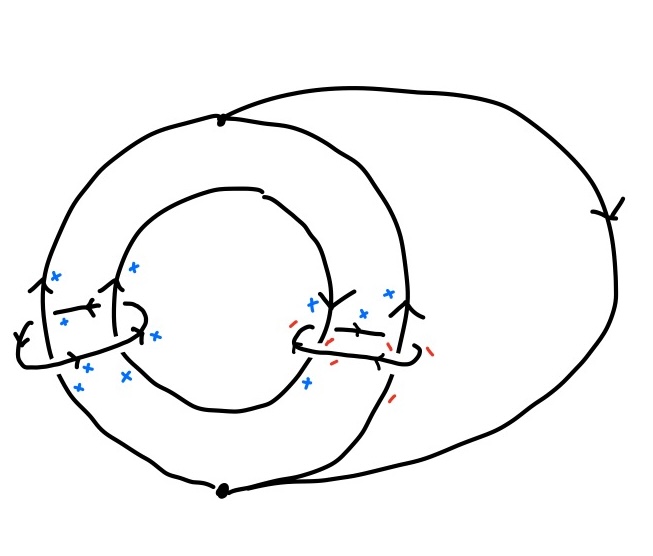}
\caption{Sign diagram for the state-sum calculation of the mapping class action on $H_2$, which yields surgeries on $4_1$ by their Heegaard splitting. }
\label{diagram_for_4_1_surgeries}
\end{figure}

\clearpage
\bibliographystyle{unsrt}
\bibliography{bibliography}

\end{document}